\documentclass[reqno]{amsart}

\usepackage{microtype}

\usepackage{mathtools}

\usepackage[shortlabels]{enumitem}
\usepackage{tabularx}

\usepackage{thmtools,thm-restate}
\usepackage{apptools}

\usepackage[
    backend=biber,
    style=alphabetic,
    sorting=anyt
]{biblatex}

\renewbibmacro*{in:}{}

\DefineBibliographyStrings{english}{
  pages = {p\adddot},
}

\DeclareFieldFormat[article]{number}{no\adddot\space#1}

\renewbibmacro*{volume+number+eid}{%
  \printfield{volume}%
  \setunit*{\addcomma\space}%
  \printfield{number}%
  \setunit{\addcomma\space}%
  \printfield{eid}}

\usepackage{graphicx}
\usepackage{relsize}
\usepackage{tikz}

\usepackage[new]{old-arrows}
\usepackage{xcolor}

\usepackage[
    colorlinks=true,
    citecolor=blue!75!black,
    linkcolor=red!75!black,
    linktocpage=true
]{hyperref}
\usepackage[capitalise,nameinlink]{cleveref}

\usepackage{nirmal}

\usetikzlibrary{decorations.markings}
\usetikzlibrary{patterns}
\usetikzlibrary{patterns.meta}

\tikzset{->-/.style={decoration={
  markings,
  mark=at position #1 with {\arrow{>}}},postaction={decorate}}}
\tikzset{-<-/.style={decoration={
  markings,
  mark=at position #1 with {\arrow{<}}},postaction={decorate}}}

\newcounter{condition}
\renewcommand{\thecondition}{\Alph{condition}}

\crefname{condition}{Condition}{Conditions}
\Crefname{condition}{Condition}{Conditions}

\newcommand{\conditionrow}[1]{%
  \refstepcounter{condition}%
  \conditionlabel{#1}%
  \text{Condition~\thecondition}%
}

\AtBeginDocument{\global\let\conditionlabel\label}
\AtAppendix{\counterwithin{lemma}{section}}

\makeatletter
\newcommand{\nobreakbefore}{\leavevmode\@nobreaktrue}
\makeatother

\usepackage[a4paper,
            bindingoffset=0.2in,
            left=1in,
            right=1in,
            top=1in,
            bottom=1in,
            footskip=.25in]{geometry}

\title{Effective statistics for quadratic congruences}
\author{Nirmal Krishnan}
\address{Department of Mathematics, University College London, Gower Street,
London WC1E 6BT, United Kingdom}
\email{nirmal.krishnan.24@ucl.ac.uk}

\begin{document}

\begin{abstract}
    We prove an effective asymptotic formula for the pair correlation of the normalised solutions $\mu/m$ of quadratic congruences $\mu^2 \equiv D \bmod m$, where $D$ is a square-free positive integer, and $m$ ranges over the positive integers. For pairs of normalised solutions with denominators less than $Q$, we obtain an error term of order $Q^{13/14+\varepsilon}$. Our approach is based on a correspondence due to Marklof and Welsh (Fine-scale distribution of roots of quadratic congruences, Duke Math. J.) relating the solutions of quadratic congruences to the tops of semicircular geodesics in $\bH$. The main input is a uniform equidistribution estimate for a lattice $\Gamma < \PSL_2(\bR)$ inside a region determined by two geodesics. Using the ideal-theoretic formulation of this correspondence, we are able to show effective joint equidistribution of solutions of quadratic congruences and associated normalised Grössencharakter angles.
\end{abstract}

\maketitle

\begingroup
\hypersetup{linkcolor=black}
\tableofcontents
\endgroup
\section{Introduction}

We are interested in effective estimates related to the distribution of the normalised roots of the congruences
\begin{equation}\mu^2 \equiv D \bmod m \label{eq:basiccongruence}\end{equation} where $D > 1$ is a fixed square-free integer, and $m$ runs over the positive integers. More specifically, let $Q_D(m)$ denote the set of solutions $\mu \in \bZ/m\bZ$ to \cref{eq:basiccongruence}. Hooley \cite{hooley} showed that the points of

\begin{equation}\mathcal{Q}_D(N) = \bigcup_{m \leq N} \left\{\frac{\mu}{m} \bmod 1 \colon \mu \in Q_D(m)\right\} ,\label{eq:unionsequence}\end{equation} where $\mathcal{Q}_D$ is taken as a multiset, equidistribute in $\bR/\bZ$, as $N \to \infty$. Duke, Friedlander, and Iwaniec \cite{dukefriedlanderiwaniec} proved equidistribution on $\bR/\bZ$ for the sequence of normalised roots when $D < 0$ and $m$ is restricted to primes. This result was extended by Tóth \cite{toth} to the case $D > 0$.

As this sequence is equidistributed, it is natural to study finer measures of pseudo-randomness. A common such measure is the pair correlation of a sequence, which is the main topic of this paper. Among many other statistics, Marklof and Welsh in \cite{marklofwelsh} found the pair correlation statistics of these solutions using tools from dynamical systems when $D \not\equiv 1 \bmod 4$. This was further extended to the case where $D \equiv 1 \bmod 4$ by Li and Welsh in \cite{liwelsh}. Li, in his thesis \cite{lithesis}, made the equidistribution results in \cite{marklofwelsh} effective, using strengthened versions of the ergodic methods used by Marklof and Welsh. Our main result is an effective version of their asymptotic formula \cite[Theorem 1.1]{marklofwelsh} for the pair correlation.

\begin{theorem}\label{thm:maintheoremcongruences}
    Let $D > 1$ a square-free integer. Write \[C_D = \begin{dcases} \frac{L(1, \chi_{4D})}{\zeta(2)}, & \text{if $D \equiv 2, 3 \bmod 4$,}\\ \frac{L(1, \chi_D)}{\zeta(2)}, & \text{if $D \equiv 1 \bmod 8$,}\\ \frac{2 L(1, \chi_D)}{\zeta(2)}, & \text{if $D \equiv 5 \bmod 8$,}\end{dcases}\] where $\chi_d$ is the primitive quadratic Dirichlet character of fundamental discriminant $d$ and $L(s, \chi_d)$ is the corresponding Dirichlet $L$-function. Define \[\SCN_{D}(Q, \xi) =
\#\left\{\begin{aligned}(m_1, \mu_1) \in \bZ^+ \times \bZ/m_1 \bZ\\ (m_2, \mu_2) \in \bZ^+ \times \bZ/m_2 \bZ \end{aligned} \;\middle|\; \begin{aligned}&m_1, m_2 < Q, \, \, \mu_1 \in Q_D(m_1), \, \,  \mu_2 \in Q_D(m_2),\\ &(m_1, \mu_1) \neq (m_2, \mu_2),\,\, \left\|\frac{\mu_1}{m_1}-\frac{\mu_2}{m_2}\right\|_{\bR/\bZ} < \frac{\xi}{C_D Q}.\end{aligned} \right\} 
\]Then, for any fixed $\xi > 0$, as $Q \to \infty$, we have

\[\SCN_D(Q, \xi) = C_D Q \int_0^\xi g_2(z) \intdee z + O_{D, \xi, \varepsilon}\left(Q^{13/14+\varepsilon}\right),\] where $g_2$ is an explicit pair correlation density depending only on $D$.
\end{theorem}

\begin{remark}\label{rem:latticechoicedivisibility}
    Using our methods and those of Marklof and Welsh, we can restrict to the sequence of normalised solutions whose denominators are divisible by a positive integer $n$. This changes the asymptotics of $\SCN_D(Q,\xi)$, which are easier to state once we translate \cref{thm:maintheoremcongruences} to a geometric statement; see \cref{thm:maintheorem,rem:latticechoice}.
\end{remark}

We prove \cref{thm:maintheoremcongruences} using the correspondence established by Marklof and Welsh and extended by Li and Welsh (see \cref{thm:quadraticcongruencebij}) which connects the solutions of these quadratic congruences to the tops of semicircular geodesics in the upper half-plane. In this geometric setting, we follow ideas due to Kelmer and Kontorovich in \cite{kelmerkontorovich}. Kelmer and Kontorovich studied the pair correlation measure related to hyperbolic angles, reducing the problem of finding the pair correlation measure to proving the equidistribution of a certain lattice in a subset of the ambient group $\PSL_2(\bR)$. Following Kelmer and Kontorovich, our approach to proving the corresponding equidistribution uses ideas due to Eskin and McMullen \cite{eskinmcmullen} and Duke, Rudnick, and Sarnak \cite{dukerudnicksarnak}, with some substantial modifications to adapt their methods to the study of geodesic tops. 

The correspondence of Marklof and Welsh also includes an angular coordinate, which is parametrised by Hecke Grössencharakters on $\bQ(\sqrt{D})$. Our methods allow us to prove effective joint equidistribution of the real parts of the tops and the corresponding angular coordinates. In terms of the arithmetic of $\bQ(\sqrt{D})$, this joint equidistribution can be expressed as follows:

\begin{theorem}\label{thm:maintheoremjoint}Let $D > 1$ be square-free, and $D \not\equiv 1 \bmod 4$. Define also $\varepsilon_+ > 1$ as a generator of the group of totally positive units of $\bZ[\sqrt{D}]$. Fix an ideal $\kn$ of $\bZ[\sqrt{D}]$. Let $\km$ be a primitive ideal, that is, an ideal not divisible by a rational integer $> 1$, and assume $\km$ lies in the same narrow ideal class as $\kn$. Choose a totally positive $\xi_\km \in \bQ(\sqrt{D})$ such that $\xi_\km \kn = \km$. Define $\mu_\km$ and $\theta_\km$ by 

    \[\mu_\km \equiv \sqrt{D} \bmod \km, \quad \quad \theta_\km \equiv \frac{1}{2 \log \varepsilon_+} \log\frac{\sigma(\xi_\km)}{\xi_\km} \bmod 1,\] where $\sigma$ is the non-trivial field automorphism of $Q(\sqrt{D})$. Then, as $\km$ runs over all the primitive ideals in the same narrow ideal class as $\kn$, the sequence $(\mu_\km/N(\km), \theta_\km)_\km$ ordered by the norm $N(\km)$ equidistributes on $\bS^1 \times \bS^1$. Moreover, this equidistribution is effective: if we count ideals $\km$ with norm up to $Q$, the discrepancy of the sequence is $O(Q^{-1/10+\varepsilon})$.
\end{theorem}

\begin{remark}
    We have attempted to optimise the error terms, and believe the error terms obtained in \cref{thm:maintheoremcongruences} and \cref{thm:maintheoremjoint} are close to the optimal ones that can be obtained with our methods. 
\end{remark}

The equidistribution of simply the angles $\theta_\km$ follows from the work of Hecke \cite{hecke} on $L$-functions of Grössencharakters. More specifically, Weyl's criterion implies that it suffices to show a power saving for the sum

\begin{equation}\sum_{\substack{\km \sim \kn\\ N(\km) \leq X\\ \text{$\km$ primitive}}} e^{2\pi i k \theta_\km} \label{eq:heckeweylsum}\end{equation} for all non-zero $k \in \bZ$. The Dirichlet series of $\exp(2\pi ik\theta_\km)$ is in turn given by

\begin{equation}\sum_{\substack{\km \in [\kn]\\ \text{$\km$ primitive}}} \frac{e^{2\pi i k \theta_\km}}{N(\km)^s} = \frac{1}{\psi_k(\kn) \zeta(2s)} \sum_{\ka \in [\kn]} \frac{\psi_k(\ka)}{N(\ka)^{s}} = \frac{1}{\psi_k(\kn) \zeta(2s)} L(s, \psi_k, \kn),\label{eq:weylsumhecke}\end{equation} where $\psi_k$ is the Grössencharakter given by \[\psi_k((\alpha)) = \left(\frac{\alpha}{\sigma(\alpha)}\right)^{-\pi i k/\log \varepsilon_+}\] for totally positive $\alpha$ and extended multiplicatively to the entire group of fractional ideals. Hecke's method gives analytic continuation of these $L$-series and suitable growth estimates in vertical strips. These facts together yield a power saving in the Weyl sum \cref{eq:heckeweylsum}. Joint equidistribution of the $\mu_\km$ and $\theta_\km$ was also shown by Marklof and Welsh (see \cite[Proposition 3.5]{marklofwelsh}), but their result is ineffective. Regarding effective results, assuming that $\bQ(\sqrt{D})$ has class number 1, Hejhal in \cite{hejhal1986roots} proves effective joint equidistribution of the $\mu_\km$ and $\theta_\km$. Furthermore, under this restriction, he obtains a better discrepancy bound of $X^{-4/35}$. Hejhal's approach is more classical, similar to \cite{Selberg:1977a} and \cite{goodlocal}, where he constructs the relevant Poincaré series and uses its analytic properties to verify Weyl's criterion. Hejhal's Poincaré series is automorphic with respect to a certain double coset decomposition of $\SL_2(\bR)$, introduced by Good in \cite{goodlocal}. We will also use this double coset decomposition. Our results are then in analogy with the pair correlation result of Kelmer and Kontorovich \cite{kelmerkontorovich} and the joint equidistribution result of Selberg \cite{Selberg:1977a}.

To be more precise with what has been proven and what we prove, let $\Gamma < G = \PSL_2(\bR)$ be a lattice with a cusp of width one at infinity. We write $\Gamma_\infty$ for the stabiliser of the cusp at infinity. A semicircular geodesic $\bc$ of $\bH$ is positively oriented if its initial and terminal endpoints, $\bc^-$ and $\bc^+$ respectively, satisfy $\bc^- < \bc^+$. The top, denoted $z_{\bc} = x_\bc + i y_\bc$, of such a geodesic is the point of largest imaginary part. Note that we only define tops for positively oriented semicircular geodesics, so negatively oriented and vertical geodesics do not have tops. We also write $\Gamma_{\bc}$ for the subgroup of motions in $\Gamma$ which stabilise $\bc$ and preserve its orientation. When comparing the tops of two geodesics, we compare them in the space $\Gamma_\infty \dom \bH$. The condition $z_{\bc_1} = z_{\bc_2}$ is thus interpreted as $x_{\bc_1} \equiv x_{\bc_2} \bmod 1$, and $y_{\bc_1} = y_{\bc_2}$. 

The first results in this geometric setting are due to Good \cite{goodlocal}. As an application of Good's general theorem, he obtains the following theorem: 

\begin{theorem}[{\cite[Theorem~4]{goodlocal}}]${}$\label{thm:goodstheorem}Let $\Gamma$ be a lattice in $G$ with a cusp of width one at infinity, and let $\bc$ be a geodesic on $\bH$ projecting to a closed geodesic on $\Gamma \dom \bH$.\begin{enumerate}[label=(\roman*), ref=\thetheorem (\roman*)]\item \label[theorem]{thm:goodpart1}
     As $Q \to \infty$, we have

    \[\#\left\{\gamma \in \Gamma_\infty \dom \Gamma / \Gamma_\bc \colon \Imm z_{\gamma \bc} > 1/Q\right\} \sim \frac{\ell(\bc)}{2\pi\Vol(\Gamma \dom \bH)} Q,\] where $\ell(\bc)$ denotes the length of the projection of the geodesic $\bc$ to $\Gamma \dom \bH$.
    \item \label[theorem]{thm:goodpart2} As $Q \to \infty$, the set 

    \[\left\{\Ree z_{\gamma \bc} \bmod 1 \colon \gamma \in \Gamma_\infty \dom \Gamma / \Gamma_\bc, \Imm z_{\gamma \bc} > 1/Q\right\}\] equidistributes in $\bR / \bZ$.
    \end{enumerate}
\end{theorem} 

\begin{remark}
    Good \cite[Theorem~4]{goodlocal} proved similar results for a set of geometric counting and equidistribution problems in $\bH$. More specifically, given two hyperbolic, parabolic, or elliptic subgroups $\Gamma_1, \Gamma_2$ of $\Gamma$, he obtains an asymptotic with error term for certain Kloosterman sums adapted to $\Gamma_1 \dom \Gamma / \Gamma_2$. The desired counting and equidistribution results follow directly from this.
\end{remark}

To study the pair correlation of the real parts of geodesic tops modulo $1$, we fix a set $\SC = \{\bc_1, \ldots, \bc_h\}$ of $\Gamma$-inequivalent positively oriented geodesics, such that each projects to a closed geodesic on $\Gamma \dom \bH$. These will be our reference geodesics, and we are interested in the spacing of their translates. To count how many tops of the translates of the geodesics in $\SC$ lie above $1/Q$, we sum the asymptotic given by \cref{thm:goodpart1} to find that there are asymptotically

\begin{equation}\frac{\ell(\SC)}{2\pi \Vol(\Gamma \dom \bH)} Q \label{eq:totalnumberoftranslates}\end{equation} translates of the geodesics in $\SC$ with tops lying above $1/Q$, where

\[\ell(\SC) = \sum_{j = 1}^h \ell(\bc_j).\] Writing 

\[V_{\SC} = \frac{\ell(\SC)}{2\pi \Vol(\Gamma \dom \bH)},\] the mean spacing of the real parts of the tops modulo 1 is $(V_\SC Q)^{-1}$ as $Q \to \infty$. Normalising the gaps by this mean spacing, we define our pair-counting set $\SN_{j, k}(Q, \xi)$ for $Q > 1, \xi > 0$ as

\begin{equation}\left\{(\gamma, \gamma') \in (\Gamma_\infty \dom \Gamma / \Gamma_{\bc_j}) \times (\Gamma_\infty \dom \Gamma / \Gamma_{\bc_k}) \;\middle|\;\begin{aligned}
  &z_{\gamma \bc_j} \not\equiv z_{\gamma' \bc_k}, \quad y_{\gamma \bc_j}, y_{\gamma' \bc_k} > 1/Q\\ &\|x_{\gamma \bc_j}-x_{\gamma' \bc_k}\|_{\bR/\bZ} < \frac{\xi}{V_\SC Q}
\end{aligned}\right\},\label{eq:correlationcountdefn}\end{equation} where we use $\|\cdot\|_{\bR/\bZ}$ to denote the distance to the closest integer. The pair correlation function of the real parts of geodesic tops, $R_2$, is then given by 

\[R_2(\xi) = \lim_{Q\to\infty} \frac{1}{V_\SC Q} \sum_{1\leq j, k \leq h} \#\SN_{j, k}(Q, \xi).\] If this pair correlation function $R_2$ is differentiable, the pair correlation density $g_2$ is in turn defined as 

\[g_2(\xi) = \frac{\dee}{\dee \xi} R_2(\xi).\] Marklof and Welsh \cite{marklofwelsh} showed the existence of the pair correlation function $R_2$, and gave an explicit description of the density as well. More specifically, they showed that 

\begin{equation}
    g_2(\xi) = \frac{1}{2\xi^2 \Vol G/\Gamma}\sum_{1 \leq j, k \leq h} \, \,\sum_{\substack{[M] \in \Gamma_{\bc_j} \dom \Gamma / \Gamma_{\bc_k}\\ M \bc_k \neq \bc_j, \overline{\bc_j}}} f_M\left(\frac{2\xi}{V_\SC}\right), \label{eq:fulldensitynotation}
\end{equation} where $\overline{\bc_j}$ denotes the geodesic $\bc_j$ but with the endpoints reversed, and $f_M$ is an explicit density function (see \cref{eq:definitionoff_M}). The result from which we infer \cref{thm:maintheoremcongruences} is the following:

\begin{restatable}{theorem}{maintheorem}\label{thm:maintheorem}
    Let $\Gamma < G$ be a lattice with a cusp of width one at infinity. Fix a set $\SC$ of positively oriented, $\Gamma$-inequivalent geodesics 

    \[\SC = \{\bc_1, \ldots, \bc_h\}\] that project to closed geodesics on $\Gamma \dom \bH$. Define

    \[\SN_{\SC}(Q, \xi) = \bigsqcup_{1 \leq j, k \leq h} \SN_{j, k}(Q, \xi).\] Let $\Theta$ be a spectral gap for $\Gamma$, and $g_2$ be the pair correlation density as in \cref{eq:fulldensitynotation}. Now for any fixed $\xi > 0$, as $Q \to \infty$, we have

    \[\#\SN_{\SC}(Q, \xi) = V_\SC Q\int_0^\xi g_2(z) \intdee z + O_{\Gamma, \SC, \xi, \varepsilon}\left(Q^{\frac{13+2\Theta}{14}+\varepsilon}\right).\]
\end{restatable}

By a spectral gap, we mean a number $\Theta \in (0, 1/2)$ such that the first non-zero eigenvalue $\lambda_1$ of the hyperbolic Laplacian on $L^2(\Gamma \dom \bH)$ satisfies

\[\lambda_1 > \frac{1}{4}-\Theta^2.\]

\begin{remark}\label{rem:latticechoice}
    Using the properties of the $\Gamma_0(n)$-action on the set of quadratic forms of discriminant $4D$, Marklof and Welsh \cite[Section 5.2]{marklofwelsh} show that considering $\Gamma = \Gamma_0(n)$ instead of $\Gamma = \PSL_2(\bZ)$ in \cref{thm:maintheorem} lets one pick out $m$ divisible by a fixed $n$ in \cref{thm:maintheoremcongruences}, as stated in \cref{rem:latticechoicedivisibility}. In this case, the constant $V_\SC$ in front of the main term changes from

    \[\frac{\ell(\SC)}{2\pi \Vol(\PSL_2(\bZ) \dom \bH)} \quad \text{to} \quad \frac{\#Q_D(n)}{[\PSL_2(\bZ)\colon \Gamma_0(n)]}\frac{\ell(\SC)}{2\pi \Vol(\PSL_2(\bZ) \dom \bH)}.\] Additionally, for $\PSL_2(\bZ)$ we can choose $\Theta = \varepsilon$. For congruence subgroups, the best known spectral gap is due to Kim and Sarnak \cite{kimsarnak}, which lets us choose $\Theta = 7/64+\varepsilon$ in \cref{thm:maintheorem}. The error term then becomes $O(Q^{423/448+\varepsilon})$.
\end{remark}
\begin{remark}\label{rem:intervalgeneralisation}
    As remarked by Kelmer and Kontorovich \cite[Remark 1.19]{kelmerkontorovich} for the case of hyperbolic angles, the pair correlation density $g_2(\xi)$ is highly non-universal, depending on the group $\Gamma$ and the choice of geodesics $\SC$. However, it does exhibit one trait of universality. If we restrict the $x$-coordinates of our tops to some interval $I \subset \bR/\bZ$, and define $\SN^I_{j, k}(Q, \xi)$ as

    \[\left\{(\gamma, \gamma') \in (\Gamma_\infty \dom \Gamma / \Gamma_{\bc_j}) \times (\Gamma_\infty \dom \Gamma / \Gamma_{\bc_k}) \;\middle|\;\begin{aligned}
  &z_{\gamma \bc_j} \neq z_{\gamma' \bc_k}, \quad x_{\gamma \bc_j}, x_{\gamma' \bc_k} \in I,\\
  &y_{\gamma \bc_j}, y_{\gamma' \bc_k} > 1/Q, \quad \|x_{\gamma \bc_j}-x_{\gamma' \bc_k}\|_{\bR/\bZ} < \frac{\xi}{V_\SC Q}
\end{aligned}\right\}.\] Additionally writing

    \[\SN_\SC^I(Q, \xi) = \bigsqcup_{1 \leq j, k \leq h} \SN_{j, k}^I(Q, \xi),\] we can show that 

    \[\#\SN_{\SC}^I(Q, \xi) = V_{\SC} |I| Q\int_0^\xi g_2(z) \intdee z + O_{\Gamma, \SC, \xi, \varepsilon}\left(Q^{\frac{13+2\Theta}{14}+\varepsilon}\right).\] The pair correlation of the tops restricted to an interval is therefore the same as the pair correlation of the whole circle with the same spacing normalisation. 
\end{remark}

Finally, we wish to mention the very general program of Parkkonen and Paulin \cite{parkkonenpaulin,parkkonenpaulinfrench} on counting common perpendiculars between two convex subsets of a negatively curved manifold. The problem of counting (and equidistribution of) geodesic tops as in \cref{thm:goodstheorem} falls into their framework, and in \cite[Théorème 5.4]{parkkonenpaulinfrench} they interpret the tops of geodesics in terms of quadratic irrationals. Their very general methods even allow them to obtain counting results akin to \cref{thm:goodpart1} for Bianchi groups, see \cite[Théorème 5.6]{parkkonenpaulinfrench}. 

\subsection*{Outline}

We describe the main ideas of the proof of \cref{thm:maintheorem}. As stated before, our strategy is similar to the methods of Kelmer and Kontorovich in \cite{kelmerkontorovich}. Informally, in the set $\SN_{j, k}(Q, \xi)$, we replace the variable $\gamma'$ by the double coset class $[M] = \gamma^{-1} \gamma' \in \Gamma_{\bc_j} \dom \Gamma / \Gamma_{\bc_k}$. Now instead of counting tuples in $\SN_{j, k}(Q, \xi)$, we fix a representative $M$ of the class $[M]$ and count elements in 

\begin{equation}\SN_{j, k, M}(Q, \xi) = \left\{\gamma \in \Gamma_\infty \dom \Gamma \;\middle|\;\begin{aligned}
  &z_{\gamma \bc_j} \neq z_{\gamma M \bc_k}, \quad y_{\gamma \bc_j}, y_{\gamma M \bc_k} > 1/Q,\\ & |x_{\gamma \bc_j}-x_{\gamma M\bc_k}| < \frac{\xi}{V_\SC Q}
\end{aligned}\right\}, \label{eq:unsmoothedMcount}\end{equation} where we have assumed $\xi/V_\SC Q < 1/2$. We can replace the condition $z_{\gamma \bc_j} \neq z_{\gamma M \bc_k}$ with the condition that $M$ is \textit{regular}, which we will define in the next section. To estimate the cardinality of the set $\SN_{j, k, M}(Q, \xi)$, we smooth it out and instead compute the volumes of the sets

\begin{equation}\SR_{j, k, M}(Q, \xi) = \left\{g \in \Gamma_\infty \dom G \colon y_{g \bc_j} > 1/Q, y_{g M \bc_k} > 1/Q, |x_{g \bc_j}-x_{g M \bc_k}| < \frac{\xi}{V_{\SC} Q}\right\}. \label{eq:firstdefnR_M}\end{equation} To be clear, the sets $\SN_{j, k, M}(Q, \xi)$ and $\SR_{j, k, M}(Q, \xi)$ are not determined by a double coset $M$ alone. However, their size and volume, respectively, are. The explicit volume computations for $\SR_{j, k, M}(Q, \xi)$ were done by Marklof and Welsh, with the volume density functions of these sets summed over all $M$ yielding the pair correlation density $g_2$. Our main task is then to control the error of smoothing $\SN_{j, k, M}(Q, \xi)$ into $\SR_{j, k, M}(Q, \xi)$. To this end, we prove that $\Gamma_\infty \dom \Gamma$ equidistributes inside $\SR_{j, k, M}(Q, \xi)$ whenever $M$ is sufficiently small (in terms of its cross-ratio parameter $q(\bc_j, M\bc_k)$, defined below).

\begin{restatable}{prop}{equidistributionprop}\label{prop:equidistributionintro}
    Fix $\xi > 0$, and assume $Q$ is sufficiently large with respect to $\xi$, $\Gamma$, and $V_\SC$. Let $M \in \Gamma$ be a regular element satisfying $|q(\bc_j, M\bc_k)| \ll Q^{(1-2\Theta)/12}$, where 
    
    \begin{equation}\label{eq:crossratio}
    q(\bc_j, M\bc_k) = \frac{r(\bc_j, M\bc_k)+1}{r(\bc_j, M\bc_k)-1}, \quad \text{and} \quad r(\bc_j, M\bc_k) = \frac{((M \bc_k)^+-\bc_j^-)((M\bc_k)^--\bc_j^+)}{((M\bc_k)^+-\bc_j^+)((M\bc_k)^--\bc_j^-)}.
    \end{equation} Then

    \[\left|\#\SN_{j, k, M}(Q, \xi) - \frac{\Vol \SR_{j, k, M}(Q, \xi)}{\Vol G/\Gamma}\right| \ll Q^{\frac{13+2\Theta}{14}+\varepsilon} q_1^{-9/7},\] where we write $q_1 = \max(1, |q(\bc_j, M\bc_k)|)$ and the implied constant depends on $\xi, \Gamma$ and $\SC$.
\end{restatable}

In the equidistribution estimate of \cite[Proposition 1.29]{kelmerkontorovich}, the dependence on $M$ is expressed in terms of the matrix norm $\|M\|$ (see \cref{eq:matrixnormdefn} for the definition of the matrix norm), whereas in \cref{prop:equidistributionintro}, the dependence is in terms of the cross-ratio parameter $q(\bc_j, M\bc_k)$. As we expand on in \cref{sec:reduction}, this parameter $q(\bc_j, M\bc_k)$ is the natural size parameter in the double coset space $\Gamma_{\bc_j} \dom \Gamma / \Gamma_{\bc_k}$.

The proof of \cref{prop:equidistributionintro} is based on the smoothing arguments introduced in \cite{eskinmcmullen} and \cite{dukerudnicksarnak}. The argument consists of two parts; in \cref{sec:prelimlemmas} we prove explicit estimates related to thickenings and thinnings of $\SR_M(Q, \xi)$, which provide the central inequality used in the proof of \cref{prop:equidistributionintro}.

Picking a cut-off parameter $R \ll Q^{(1-2\Theta)/12}$, we can apply \cref{prop:equidistributionintro} to write $\#\SN_{j, k}(Q, \xi)$ as 

\begin{equation}\begin{aligned}\#\SN_{j, k}(Q, \xi) = \, \, &\frac{1}{\Vol G/\Gamma}\sum_{\substack{[M] \in \Gamma_{\bc_j} \dom \Gamma / \Gamma_{\bc_k}\\ \text{$[M]$ regular}\\ |q([M])| < R}} \Vol \SR_{j, k, M}(Q, \xi)\\ &+ \sum_{\substack{[M] \in \Gamma_{\bc_j} \dom \Gamma / \Gamma_{\bc_k}\\ \text{$[M]$ regular}\\ |q([M])| \geq R}} \#\SN_{j, k, M}(Q, \xi) + O_{\xi, \Gamma, \SC}\left(Q^{\frac{13+2\Theta}{14}}\right).\end{aligned}\label{eq:equidistributionvolumecomputation}\end{equation} For the sum over $|q(M)| \geq R$, we first use \cref{lemma:q<1good}, which states that once $q(\bc_j, M\bc_k)$ becomes sufficiently negative (depending on $\xi, \Gamma$ and $\SC$), the sets $\SR_{j, k, M}(Q, \xi)$ are empty. Thus, assuming that $Q$ is sufficiently large, we can discard the tail $q \leq -R$. For the remaining tail sum, we return to counting pairs $(\gamma, \gamma') \in \Gamma_{\infty}\dom[(\Gamma/\Gamma_{\bc_j}) \times (\Gamma/\Gamma_{\bc_k})]$. Thus, the sum over $q(M) \geq R$ can be written as $\# \SE_R$, defined as 

 \begin{equation}\left\{(\gamma, \gamma') \in \SN_{j, k}(Q, \xi) \colon q(\gamma \bc_j,\gamma' \bc_k) \geq R\right\}\label{eq:definitionoferror}.\end{equation}

We deal with the error term $\SE_R$ using a geometric argument. This gives us the following proposition:

\begin{restatable}{prop}{errorprop}\label{prop:errorcountintro}
    Let $R > 0$ be a parameter satisfying

    \[R > \frac{\xi^2}{2 V_\SC^2} - 1\] and let $\SE_R$ be as in \cref{eq:definitionoferror}. Then

    \begin{equation}\#\SE_R \ll_{\Gamma, \SC, \xi} \frac{Q \log Q}{R}. \label{eq:errorequation}\end{equation}
\end{restatable}

Combining \cref{prop:equidistributionintro} and \cref{prop:errorcountintro}, we arrive at \cref{thm:maintheorem}.

\subsection*{Acknowledgements}
    I wish to thank my PhD advisor, Yiannis Petridis, for suggesting the problem, useful discussions, and for helpful comments on earlier drafts of this paper. This work was supported by the Additional Funding Programme for Mathematical Sciences, delivered by EPSRC (EP/V521917/1) and the Heilbronn Institute for Mathematical Research.

\subsection*{AI usage disclosure}
    Generative AI was used to check for typos and notational errors. The text and mathematical ideas are the author's own. 

\section{Background}\label{sec:background}

We use $\bH$ to denote the upper half-plane $\{x+iy \in \bC \colon y > 0\}$, which is acted on by the group of linear fractional transformations $G = \PSL_2(\bR)$. Within this group $G$, we consider a lattice $\Gamma$, that is, a discrete co-finite subgroup of $G$. We will assume that $\Gamma$ has a cusp of width one at infinity. The function space $L^2(\Gamma \dom \bH)$ has an inner product given by 

\[\gen{f, g} = \int_{\Gamma \dom \bH} f(z) \overline{g(z)} \frac{\dee x \dee y}{y^2}, \quad z = x + iy.\]

As we stated in the introduction, there is an analogy between the tops of geodesics and hyperbolic angles, which prompted our interest in this problem. To discuss the analogy further, let us define hyperbolic angles. We first fix $i$ as our reference point. For a point $z$ in the upper half-plane, let $r_z$ be the length of the geodesic segment between $i$ and $z$, and let $\phi_z$ be the angle this geodesic segment makes with the imaginary axis. The coordinates $(r_z, \phi_z)$ are called geodesic polar coordinates on $\bH$. Similarly, for a motion $\gamma \in \Gamma$ not stabilising $i$, we write $(r_\gamma, \phi_\gamma)$ for the geodesic polar coordinates of $\gamma i$. The study of hyperbolic angles is then the study of the sequence $(\phi_\gamma)_{\gamma \in \Gamma}$, where we order the $\gamma$ by $r_\gamma$. Kelmer and Kontorovich \cite{kelmerkontorovich} compute the pair correlation of this sequence by noting that these coordinates can be read off directly from the $KAK$ (Cartan) decomposition of $\PSL_2(\bR)$. To be more explicit, define the one-parameter subgroups $K, A, N$ and $H$ of $\PSL_2(\bR)$ as

\begin{equation}\begin{alignedat}{2}
&K = \left\{k(\theta) = \begin{pmatrix} \cos \theta/2 & \sin \theta/2\\ -\sin \theta/2 & \cos \theta/2\end{pmatrix} \colon \theta \in [0, 2\pi)\right\},
&&\, A = \left\{a(y) = \begin{pmatrix} y^{1/2} & 0\\ 0 & y^{-1/2}\end{pmatrix}, y \in \bR^+\right\},\\
&H = \left\{h(t) = \begin{pmatrix} \cosh t/2 & \sinh t/2\\ \sinh t/2 & \cosh t/2\end{pmatrix} \colon t \in \bR\right\}, 
&&\,N = \left\{n(x) = \begin{pmatrix} 1 & x\\ 0 & 1\end{pmatrix} \colon x \in \bR\right\}.\end{alignedat} \label{eq:subgroupdefns}\end{equation}

Given a decomposition of $\gamma$ as $\gamma = k(\phi)a(e^{-r})k(\theta)$, it turns out that $(r, \phi)$ are geodesic polar coordinates of $\gamma i$. The central diagonal matrix encodes the size of $\gamma$; in the case of the Cartan decomposition, this is given by the matrix norm $\|\gamma\|$, defined as \begin{equation}
    \|\gamma\|^2 = \left\|\begin{pmatrix} a & b \\ c & d \end{pmatrix}\right\|^2 = a^2+b^2+c^2+d^2.\label{eq:matrixnormdefn}
\end{equation} This is related to the central $r_\gamma$ coordinate by $\|\gamma\|^2 = 2 \cosh r_\gamma$. The left $K$-coordinate $\phi$ is recorded as the angular coordinate of $\gamma i$. This same structure is present for the double coset decomposition relevant to geodesic tops.

Let us now introduce the decomposition useful to us. 

\begin{lemma}[{\cite[Lemma~1]{goodlocal}}]\label{lemma:doublecosetdecompositionlemma}
        Let $g$ be an element of $\SL_2(\bR)$ with $d^2 \neq c^2$. Then $g$ has the following decomposition: 

        \begin{align*}g = \begin{pmatrix} a & b \\ c & d\end{pmatrix} &=\sgn(d)\begin{pmatrix} 1 & x \\ 0 & 1\end{pmatrix} \begin{pmatrix} y^{1/2} & 0 \\ 0 & y^{-1/2}\end{pmatrix} \begin{pmatrix}
            \cosh t/2 & \sinh t/2\\ \sinh t/2 & \cosh t/2
        \end{pmatrix}\end{align*} when $d^2 > c^2$, and \begin{align*}g = \begin{pmatrix} a & b \\ c & d\end{pmatrix} &=\sgn(c)\begin{pmatrix} 1 & x \\ 0 & 1\end{pmatrix} \begin{pmatrix} y^{1/2} & 0 \\ 0 & y^{-1/2}\end{pmatrix} \begin{pmatrix}
            \cosh t/2 & \sinh t/2\\ \sinh t/2 & \cosh t/2
        \end{pmatrix}\begin{pmatrix} 0 & -1 \\ 1 & 0\end{pmatrix}\end{align*} when $c^2 > d^2$.
        
        The coordinates $(x, y, t)$ are given by

        \begin{equation}x = \frac{bd-ac}{d^2-c^2}, \quad y = \frac{1}{|d^2-c^2|}, \quad t = \begin{cases} 2\arctanh(c/d), &\quad \text{if $d^2 > c^2$}\\ 2\arctanh(-d/c), &\quad \text{if $c^2 > d^2$.
        }\end{cases}\label{eq:doublecosetrepresentation}\end{equation}
\end{lemma}

This decomposition has a useful interpretation in terms of geodesic tops, suggested by the notation used; write $\bc_0$ for the geodesic from $-1$ to $1$. Now the coordinates of the top of the geodesic $g \bc_0$ (assuming it is positively oriented) are given by $z_{g \bc_0} = x + iy$, where $x, y$ are as in \cref{eq:doublecosetrepresentation}. The sign of $d^2-c^2$ determines the orientation of the geodesic; if $d^2-c^2 > 0$, $g \bc_0$ is positively oriented and if it is negative, $g \bc_0$ is negatively oriented. In the region $d^2 = c^2$, the geodesic $g \bc_0$ is vertical, and so this decomposition is not valid there. By working in $\PSL_2(\bR)$, we can forgo the initial sign factors in the decomposition given by \cref{lemma:doublecosetdecompositionlemma}. Furthermore, as stated in the introduction, we can restrict our attention to the subset $G^\ast$ of $G$, where $g \bc_0, g \in G^\ast$ is positively oriented. This subset is explicitly given by \[G^\ast = \{g \in G \colon d^2 - c^2 > 0\}.\] On $G^\ast$, we define $x[g], y[g],$ and $t[g]$ to be the coordinates $(x, y, t)$ given by \cref{eq:doublecosetrepresentation}.

In analogy to the Cartan decomposition, the size parameter by which we order our tops is the height $y[g]$ of the top $g \bc_0$. The measurement analogous to the angle $\phi$ (taken modulo $2\pi$) is the real part of the top, $x[g]$, taken modulo $1$.

It is important for us to be able to integrate over the group $G$ in these coordinates, which we call $NAH$ coordinates. We compute the Haar measure of $G$ in terms of this decomposition as (see \cite[Equation (2.10)]{marklofwelsh})

\[\intdee g = \intdee x \frac{\dee y}{y^2} \intdee t.\]

\section{Reduction to good relative elements}\label{sec:reduction}

In this section, we explain the reduction of the problem of computing the pair correlation density to the study of the sets $\SR_{j, k, M}(Q, \xi)$ for suitable $M \in \Gamma,$ as given in \cref{eq:firstdefnR_M}. Furthermore, we will show that it suffices to consider matrices $M$ which satisfy a technical condition; we call matrices satisfying this condition \textit{good}. Restricting to these good $M$ allows us to improve on the error term in \cref{thm:maintheorem}. 

As we remarked in the outline, the sets $\SN_M(Q, \xi)$ and $\SR_M(Q, \xi)$ are not well-defined if $M$ is only determined up to a double coset in $\Gamma_{\bc_j} \dom \Gamma / \Gamma_{\bc_k}$. For clarity, we write $M \in \Gamma$ for the representative of the double coset class $[M] \in \Gamma_{\bc_j} \dom \Gamma / \Gamma_{\bc_k}$. First, we observe that instead of considering tuples \[(\gamma, \gamma') \in (\Gamma_\infty \dom \Gamma / \Gamma_{\bc_j})\times(\Gamma_\infty \dom \Gamma / \Gamma_{\bc_k}),\] we can instead choose 

\[(\gamma, \gamma') \in \Gamma_\infty \dom [(\Gamma /\Gamma_{\bc_j}) \times (\Gamma / \Gamma_{\bc_k})],\] where the quotient is taken with respect to the simultaneous action of $\Gamma_\infty$ on both coordinates. Doing this changes the spacing condition 

\[\|x_{\gamma \bc_j} - x_{\gamma' \bc_k}\|_{\bR/\bZ} <\frac{\xi}{V_\SC Q}\] into

\[|x_{\gamma \bc_j} - x_{\gamma' \bc_k}|<\frac{\xi}{V_\SC Q},\] assuming that $\xi/(V_\SC Q) < 1/2$. Now, we associate to each pair $(\gamma, \gamma')$ the double coset \[[M] = [\gamma^{-1} \gamma'] \in \Gamma_{\bc_j} \dom \Gamma / \Gamma_{\bc_k}.\] Let $\gamma_1$ and $\gamma_2$ lie in $\Gamma_\infty \dom \Gamma$. Choose also a representative $M$ of the relative class $[M]$. Now the tuples \[(\gamma_1 \Gamma_{\bc_j}, \gamma_1 M \Gamma_{\bc_k}), (\gamma_2 \Gamma_{\bc_j}, \gamma_2 M \Gamma_{\bc_k}) \in \Gamma_\infty \dom [(\Gamma /\Gamma_{\bc_j}) \times (\Gamma / \Gamma_{\bc_k})]\] are the same only if \[\gamma_1 \equiv \gamma_2 \bmod \Gamma_{\bc_j} \cap M \Gamma_{\bc_k} M^{-1},\] that is, $\gamma_2^{-1} \gamma_1$ fixes $\bc_j$ and $M \bc_k$, and therefore fixes the endpoints of these geodesics. A non-identity Möbius transform can only fix two points, and so either $\bc_j = M\bc_k$ or $\bc_j = M \overline{\bc_k}$, where $\overline{\bc}$ denotes the same geodesic but with orientation reversed. In the first case, the condition \[z_{\gamma \bc_j} \neq z_{\gamma M \bc_k}\] is not satisfied for any $\gamma \in \Gamma_\infty \dom \Gamma$. If $\bc_j = M \overline{\bc_k}$, then either $\gamma \bc_j$ or $\gamma M\bc_k$ is negatively oriented. As we do not consider negatively oriented geodesics to have tops, this case does not contribute to our counting. We can therefore remove the condition that the tops are distinct by restricting our counting to the $M$ for which \[\Gamma_{\bc_j} \cap M \Gamma_{\bc_k} M^{-1}\] is trivial. We call these $M$ \textit{regular}. Note that if $M$ is regular, so is every element in its class $[M]$. Using this parametrisation of the tuples $(\gamma, \gamma')$, we find that the pair correlation count $\#\SN_{j, k}(Q, \xi)$ is given by 

\begin{equation}\#\SN_{j, k}(Q, \xi) = \sum_{\substack{[M] \in \Gamma_{\bc_j} \dom \Gamma / \Gamma_{\bc_k}\\ \text{$M$ regular}}} \#\SN_M(Q, \xi), \label{eq:unsmoothecountoversum}\end{equation} where $\SN_M(Q, \xi)$ is defined as in \cref{eq:unsmoothedMcount}. Note that changing $M$ by an element in $\Gamma_{\bc_k}$ on the right keeps $\SN_M(Q, \xi)$ invariant, but acting on $M$ on the left by an element $\eta_j \in \Gamma_{\bc_j}$ translates the set $\SN_M(Q, \xi)$ to the set $\SN_M(Q, \xi)\eta_j^{-1}$. The choice of representative $M$ is thus quite harmless, as we care mostly for the volume of the set $\SR_M(Q, \xi)$.

The continuous set corresponding to $\SN_{j, k, M}(Q, \xi)$, introduced in \cref{eq:firstdefnR_M}, is

\begin{equation}\SR_{j, k, M}(Q, \xi) = \left\{g \in \Gamma_\infty \dom G \colon y_{g \bc_j} > 1/Q, y_{g M \bc_k} > 1/Q, |x_{g \bc_j} - x_{g M \bc_k}| < \frac{\xi}{V_\SC Q}\right\}. \label{eq:setRdefinition}\end{equation} For the explicit computations in \cref{sec:prelimlemmas}, we want to use the coordinates given to us by \cref{lemma:doublecosetdecompositionlemma}. Let $g_{\bc_j} \in \PSL_2(\bR)$ be a map such that $g_{\bc_j} \bc_0 = \bc_j$, and the same for $g_{\bc_k}$. Define $M_{j, k} = g_{\bc_j}^{-1} M g_{\bc_k}$. Now there is a measure-preserving bijection from $\SR_{j, k, M}(Q, \xi)$ to

\begin{equation}\ST_{j, k, M}(Q, \xi) = \left\{g \in \Gamma_\infty \dom G \colon y[g] > 1/Q, y[gM_{j, k}] > 1/Q, |x[g] - x[gM_{j, k}]| < \frac{\xi}{V_\SC Q} \right\}  \label{eq:TMdefinitioncoordinates}\end{equation} via right-multiplication by $g_{\bc_j}$.

To define a good element $M$, we need to first define the sign, $\sgn(\bc_j, M\bc_k)$, of the configuration formed by the geodesics $\bc_j$ and $M\bc_k$. We say that $M$ has positive sign if $(M \bc_k)^-$ lies between the endpoints of $\bc_j$, and negative if it lies outside of the endpoints of $\bc_j$. Note that as $M$ is regular, the initial endpoint of $M \bc_k$ cannot be $(\bc_j)^\pm$. Now for a regular $M \in \Gamma$ to be \textit{good}, we require either that $\sgn(\bc_j, M\bc_k) = 1$, or $q(\bc_j, M \bc_k) < 1$, where $q(\bc_j, M \bc_k)$ is the cross-ratio parameter defined in \cref{eq:crossratio}. This cross-ratio parameter depends only on the class $[M]$ of $M$. Furthermore, as an $\eta_j \in \Gamma_{\bc_j}$ maps the two connected components of $\bH \setminus \bc_j$ to themselves, we see that the sign of $M$ with respect to the geodesics $\bc_j$ and $\bc_k$ is also well defined on classes in $\Gamma_{\bc_j} \dom \Gamma / \Gamma_{\bc_k}$.

\begin{figure}
    \centering
    \begin{tabular}{c @{\hspace{1em}} c}
    \raisebox{5mm}{
    \begin{tikzpicture}[baseline=(current bounding box.north)]
        \draw[semithick] (-4,0) -- (4,0);
        \draw[-<-=.6,black,semithick]
            (0.5,0) arc (0:180:1.5);
        \draw[-<-=.3,magenta,semithick]
            (3,0) arc (0:180:1);
        \draw[-<-=.3,blue,semithick]
            (0.7,0) arc (0:180:2);
        \draw[-<-=.3,red,semithick]
            (-0.2,0) arc (0:180:1);
        \node[minimum width=0.3, minimum height=0.1,purple] at (2.75,1) {\smaller $\bc_3$};
        \node[minimum width=0.3, minimum height=0.1,black] at (-1.6,1.6) {\smaller $\bc$};
        \node[minimum width=0.3, minimum height=0.1,red] at (-0.5,1) {\smaller $\bc_2$};
        \node[minimum width=0.3, minimum height=0.1,blue] at (-0.07,1.9) {\smaller $\bc_1$};
    \end{tikzpicture}}&
 
    \begin{tabular}[t]{c|c|c}
        $j$ & $\sgn(\bc, \bc_j)$ & $q(\bc, \bc_j)$ \\ \hline
        $1$ & $-1$ & $> 1$ \\
        $2$ & $1$  & $> 1$ \\
        $3$ & $-1$ & $< -1$
    \end{tabular}
    \end{tabular}
        \caption{Configurations of geodesics with their signs
      and cross-ratio parameters.}
    \label{fig:signandcrossratio}

    \par
\end{figure}
When the geodesics $\bc_j, \bc_k$ are clear from context, we will simply write $q(M)$ (or $q([M])$ for a class $[M]$) for $q(\bc_j, M \bc_k)$. Good elements satisfy the uniform estimates given by \cref{lemma:derivativecontrol}, which leads to a slight improvement in the error term. Before proving the required properties of good elements, we need a bound on the number of regular classes $[M]$ with $|q([M])| \leq R$. It is known from \cite{goodlocal} that

\begin{equation}\#\{[M] \in \Gamma_{\bc_j} \dom \Gamma / \Gamma_{\bc_k} \colon |q(\bc_j, M\bc_k)| \leq R\} = \frac{2\ell(\bc_k)\ell(\bc_j)}{\pi \Vol(\Gamma \dom\bH)} R + O(R^{2/3}).\label{eq:goodhyphyp}\end{equation} We have written the formula in the case where no exceptional eigenvalues exist for simplicity. The asymptotic \cref{eq:goodhyphyp} is a special case of the general theorem of Good, as is \cref{thm:goodpart1}. For our purposes, the simple upper bound \cite[Lemma 4.5]{marklofwelsh}, which states that 

\begin{equation}\#\{[M] \in \Gamma_{\bc_j} \dom \Gamma / \Gamma_{\bc_k} \colon |q(\bc_j, M\bc_k)| \leq R\} \ll R\label{eq:Mcountsimple}\end{equation} suffices. The next lemma shows that there are only finitely many contributing classes with $q < 1$. This will allow us to deal with this problematic set separately.

\begin{lemma}\label{lemma:q<1good}
    There are only finitely many regular classes $[M] \in \Gamma_{\bc_j} \dom \Gamma /\Gamma_{\bc_k}$ with $q(M) < 1$ and $\SR_{j, k, M}(Q, \xi)$ non-empty for any $M \in [M]$. More specifically, if $q(M) < 0$, then $\SR_{j, k, M}(Q, \xi)$ is empty unless \[2 |q(M)| + 2 \leq \frac{\xi^2}{V_\SC^2}.\]
\end{lemma}

\begin{proof}
     By \cref{eq:Mcountsimple}, there are only finitely many classes $[M]$ with $|q([M])| < 1$. We can therefore assume that $q(M) < -1$. Recall that $q(M) = q(\bc_j, M\bc_k)$ is defined in terms of the endpoints of the geodesics $\bc_j$ and $M \bc_k$. By the invariance of the cross-ratio under Möbius transforms, we know that
    
    \[r(\bc_j, M\bc_k) = r(g \bc_j, gM \bc_k), \quad \text{so}\quad q(\bc_j, M\bc_k) = q(g \bc_j, gM\bc_k).\] Now, expressing $q$ in terms of the coordinates of the tops, we find that 
    
    \begin{equation}q(M) = \frac{y_{g\bc _j}^2 + y_{gM \bc_k}^2 - (x_{g\bc_j} -x_{gM \bc_k})^2}{2 y_{g\bc_j}y_{gM \bc_k}}. \label{eq:crossratiotops}\end{equation} If $q(M)$ is negative, this implies that

    \[2|q(M)| = \frac{(x_{g\bc_j}-x_{gM\bc_k})^2}{y_{g\bc_j}y_{g M \bc_k}} - \left(\frac{y_{g\bc_j}}{y_{g M \bc_k}} + \frac{y_{gM\bc_k}}{y_{g \bc_j}}\right).\] Rearranging, using the arithmetic-geometric mean inequality and the spacing condition for $g \in \SR_{j, k, M}(Q, \xi)$, we obtain

    \[2|q(M)| + 2 \leq \frac{\xi^2}{V_\SC^2},\] which proves the lemma. 
\end{proof}

Note that from \cref{eq:crossratiotops}, if $(\gamma, \gamma') \in \SN_{j, k}(Q, \xi)$, then we can bound the ratios of the $y$-coordinates of the tops of $\gamma \bc_j$ and $\gamma' \bc_k$ from below in terms of $q(\gamma \bc_j, \gamma' \bc_k)$. We record this as the following lemma:

\begin{lemma}\label{lemma:crossratiotops}
    Let $(\gamma, \gamma') \in \SN_{j, k}(Q, \xi)$. Then we have the estimate
    
\[|q(\gamma \bc_j, \gamma' \bc_k)| \ll_{\xi, \Gamma, \SC}  \max\left(\frac{y_{\gamma \bc_j}}{y_{\gamma' \bc_k}}, \frac{y_{\gamma' \bc_k}}{y_{\gamma \bc_j}}\right).\]
\end{lemma}

For all regular $M$, the cross-ratio parameter $q(M)$ is preserved under inversion. Additionally, for $M$ with $q(M) > 1$, inversion flips the sign of $M$.

\begin{lemma}\label{lemma:reductiontogood}
    Let $M \in \Gamma$ be a regular element with $q(\bc_j, M \bc_k) > 1$. Then the map $\gamma \mapsto \gamma M$ is a bijection between

    \[\SN_{j, k, M}(Q, \xi) \leftrightarrow \SN_{k, j, M^{-1}}(Q, \xi).\] Furthermore, $q(\bc_j, M\bc_k) = q(\bc_k, M^{-1} \bc_j)$, and if $q(\bc_j, M\bc_k) > 1$, then \begin{equation}
        \label{eq:signreversing} \sgn(\bc_j, M\bc_k) = - \sgn(\bc_k, M^{-1} \bc_j).
    \end{equation}
\end{lemma}

\begin{proof}
    The first two claims of the lemma are clear from the definitions. To show the third claim, note that the condition $q > 1$ implies that the geodesics $\bc_j$ and $M \bc_k$ are nested. The claim is then that if, say, $\bc_j$ lies nested within $M \bc_k$, then $M^{-1} \bc_j$ lies nested within $\bc_k$ (or vice versa). Let $D(\bc)$ be the (oriented) interior of the region cut out by the geodesic $\bc$. More specifically, it is defined as the region that is to the right of the oriented geodesic $\bc$. Now, the statement we wish to prove is simply that if \[D(\bc_j) \subset D(M\bc_k),\] then the reverse inclusion holds for $M^{-1}$, which is clear from the properties of inverses.  
\end{proof}

\begin{figure}
    \centering
    \begin{tikzpicture}
    \draw[semithick] (-3.5,0) -- (3.5,0);
    \draw[->-=.6,red,semithick] (0.5,0) arc (0:180:1.5);
    \draw[-<-=.39,blue,semithick,pattern={Lines[angle=135,distance=5.5pt]},
          pattern color=blue] (3, 0) arc(0:180:1);
    \fill[pattern={Lines[angle=45,distance=6pt]},
          pattern color=red, even odd rule] 
    (-3.5,-0) rectangle (3.5,2.5)   
    (0.5,0) arc (0:180:1.5);         
    \node[minimum width=0.3, minimum height=0.1,blue] at (2.5,1.05) {\tiny $\bc$};
    \node[minimum width=0.3, minimum height=0.1,red] at (-1.5,1.3) {\tiny $\bd$};
\end{tikzpicture}
    \caption{The oriented interiors $D(\bd)$ and $D(\bc)$ to the right of the oriented geodesics, shaded in red and blue, respectively.}
    \label{fig:interiors}
\end{figure}
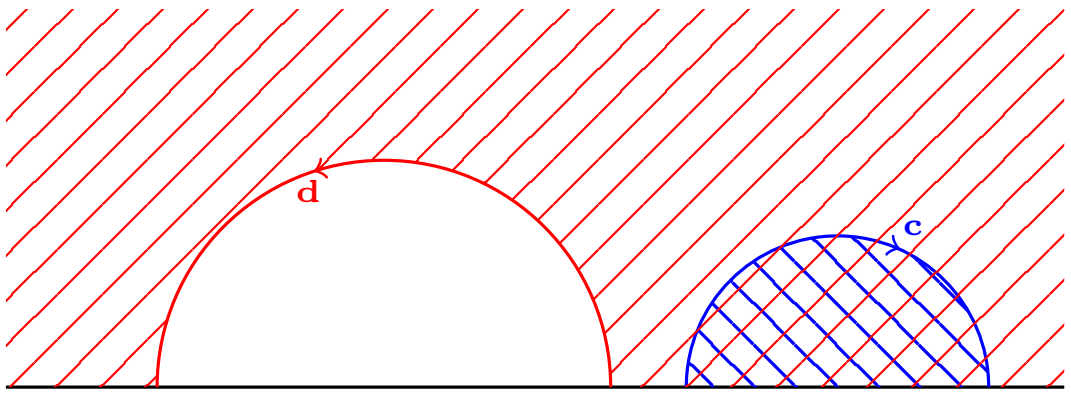

Note that this bijection is also a volume-preserving bijection between the sets $\SR_{j, k, M}(Q, \xi)$ and $\SR_{k, j, M^{-1}}(Q, \xi)$. The pertinent properties of the sets $\SR_{j, k, M}(Q, \xi)$ are their volume and how the lattice $\Gamma_\infty \dom \Gamma$ is positioned within them. Both these properties are invariant under this bijection. This means that we can work with good $M$ most of the time, and easily transfer results (related to these two properties) from good elements to their corresponding bad elements.

\section{Thickening and thinning}\label{sec:prelimlemmas}

Throughout this section, we fix $\bc_j$ and $\bc_k$, and suppress their indices when there is no ambiguity. To prove the equidistribution of the lattice $\Gamma_\infty \dom \Gamma$ inside the set $\SR_M(Q, \xi)$, we need to understand how the coordinates of $g \in \SR_M(Q, \xi)$ transform after multiplying on the left and the right by suitable neighbourhoods of the identity of $G$. These computations are more convenient in $\ST_M(Q, \xi)$, as we can use the $NAH$ coordinates.

There are two technical problems that stop us from working directly with the sets $\ST_M$. The first is that the sets $\ST_M(Q, \xi)$ are not well-rounded (see \cite{eskinmcmullen} for the definition and more discussion on well-roundedness). To this end we introduce a truncation in the $y$-direction, defining \[\ST_M(Q, \xi; Y) = \ST_M(Q, \xi) \cap \left\{g \in \Gamma_\infty\dom G\colon y[g] < Y/Q\right\}.\] Define also $\SR_M(Q, \xi; Y) = \ST_M(Q, \xi; Y) g_{\bc_j}^{-1}$. The more immediate problem is that as $g \in \ST_M(Q, \xi)$ is defined as a left coset, multiplication on the left by a neighbourhood of $G$ is not well defined. We remedy this by lifting the set $\ST_M(Q, \xi)$ up to the group $G$ and truncating the $x$-coordinate. Let $X$ be a real number, and define

\[\SW_M(Q, \xi; X) = \left\{g \in G \colon y[g] > 1/Q, y[gM_{j, k}] > 1/Q, |x[g]-x[gM_{j, k}]| < \frac{\xi}{V_{\SC} Q}, |x[g]| < X\right\},\] and define its $Y$-truncation $\SW_M(Q, \xi; X, Y)$ as 

\[\SW_M(Q, \xi; X, Y) = \SW_M(Q, \xi; X) \cap \left\{g \in G^\ast \colon y[g] < Y/Q\right\}.\] The $X$-truncation is much more harmless than the $Y$-truncation, and we will suppress it from our notation. That is, we will write

\[\SW_M(Q, \xi; Y) \quad \text{for} \quad \SW_M(Q, \xi; X, Y),\] where the value of $X$ can change from line to line, but is always greater than $3$ and less than $100$. Our estimates are uniform in this interval, so we can forgo any dependence on $X$.

The neighbourhoods of the identity we use for our thickenings are \begin{equation*}U(\delta) = \left\{n(\omega)a(s+1)h(\tau) \colon |\omega|, |s|, |\tau| \leq \delta\right\}\label{eq:Uneighbourhooddefinition}\end{equation*} on the left and

\[V(\varepsilon, \rho) = \left\{n_-(a) h(r) n_+(b) \colon |a|, |b| \leq \varepsilon e^{-2\rho}, |r| \leq \varepsilon\right\}\] on the right, where $n_-(a)$ and $n_+(b)$ are given by

\[ N_+ = \left\{n_+(b) = \begin{pmatrix}
    1+b & -b \\ b & 1-b
\end{pmatrix} \colon b \in \bR\right\}, N_- = \left\{n_-(a) = \begin{pmatrix}
    1+a & a \\ -a & 1-a
\end{pmatrix} \colon a \in \bR\right\}.\] The groups $N_+$ and $N_-$ are the stable and unstable subgroups, respectively, of the geodesic flow along $\bc_0$. We choose these groups as they interact nicely with the stabiliser $H$ of $\bc_0$. More specifically, we have

\begin{equation}h(t)n_-(a) h(-t) = n_-(e^{-t} a), \quad h(t) n_+(b)h(-t) = n_+(e^{t}b).\label{eq:commutationrelationproper}\end{equation} Using these neighbourhoods, for a fixed set of parameters $\delta, \varepsilon, \rho$, we define the thickening of a set $A \subset G$, $A^+$, to be 
    
    \begin{equation}A^+ = U(\delta) \cdot A \cdot V(\varepsilon, \rho)\label{eq:thickeningdefn}\end{equation} and the thinning $A^-$ by

    \begin{equation}A^- = \bigcap_{\substack{u \in U(\delta)\\ v \in V(\varepsilon, \rho)}} u \cdot A \cdot v. \label{eq:thinningdefn}\end{equation}Our goal in this section is to show that as long as the neighbourhoods $U, V$ are sufficiently small, the thickenings and thinnings of $\SW_M$ do not change its size by much, see \cref{lemma:mainthickening}.

The key input for the proof of this lemma is the following expression for the coordinates of $gM_{j, k}$, when $M_{j, k} = g_{\bc_j}^{-1} M g_{\bc_k}$, and $M$ is a fixed regular element in $\Gamma$. This observation was made by Marklof and Welsh \cite[Proof of Proposition 4.4]{marklofwelsh}.

\begin{lemma}\label{lemma:M-lemma}
    Let $M \in \Gamma$ be regular, and define $\tau_M(g) = t[g]-t_M$, where \[t_M = \begin{cases}2\arctanh(-(M_{j, k} \bc_0)^-),\quad &\text{when $\sgn M = 1$}\\ 2\arccoth(-(M_{j, k}\bc_0)^-) \quad &\text{when $\sgn M = -1$}\end{cases}.\] Define also $q(M_{j, k}) = q(\bc_0, M_{j, k} \bc_0)$, and the functions

    \begin{equation}F_X(t) = \frac{T^2+2Tq(M_{j, k})+1}{T+q(M_{j, k})}, \quad F_Y(t) = \frac{1-T^2}{T+q(M_{j, k})},\label{eq:F_XF_Ydefinition}\end{equation} where $T = \tanh t/2$ when $M$ has a positive sign, and $T = \coth t/2$ when $M$ has a negative sign. Then we have the formulas

    \[x[gM_{j, k}]-x[g] = \frac{y[g]}{2}F_X(\tau_M(g)), \quad y[gM_{j, k}] = \frac{y[g]}{2} F_Y(\tau_M(g)).\]
     
\end{lemma}

\begin{proof}
    We will only prove the lemma when $M$ has a positive sign, as the other case is analogous. Let $T$ and $t_M$ be as in the statement of the lemma, and let us write $q = q(M_{j, k})$ and $r = r(\bc_0, M_{j, k}\bc_0) = r(M_{j, k})$. By definition, we have $g = n(x[g])a(y[g])h(\tau_M(g))h(t_M)$. By the invariance of the cross-ratio under Möbius transformations, 

    \[r = (-1, 1; (M_{j, k}\bc_0)^+, (M_{j, k} \bc_0)^-) = (-1, 1; (h(t_M)M_{j, k} \bc_0)^+, 0).\] Solving this in terms of the right endpoint of $h(t_M) M_{j, k} \bc_0$, we find that 

    \[(h(t_M) M_{j, k} \bc_0)^+ = \frac{r-1}{r+1} = q^{-1}.\] Applying the transformation $n(x[g])a(y[g])h(\tau_M(g))$ to the endpoints $0$ and $q^{-1}$, we obtain the lemma. 
\end{proof}

\begin{remark}\label{rem:moduloremark}
    Note that $t_M$ depends on the representative $M$. However, if $\eta \in \Gamma_{\bc_j}$ and $g_{\bc_j}^{-1} \eta g_{\bc_j} = h(s)$, then $t_{\eta M} = t_M - s$. Therefore \[\tau_{\eta M}(g h(-s)) = \tau_M(g),\] so $\tau$ is preserved under the identification \[\ST_M(Q, \xi) \to \ST_{\eta M}(Q, \xi), \quad g \mapsto gh(-s).\]
\end{remark}

To prove \cref{lemma:mainthickening}, we need to control the coordinates of $ugv$ and of $ugvM_{j, k}$ for $u \in U(\cdot), v \in V(\cdot, \cdot)$ and $g \in G^\ast$. To estimate the coordinates of $ugv$, we simply multiply out all the matrices involved to obtain the following:

\begin{lemma}\label{lemma:ugvlemma}
    Let $g \in G^\ast$ with $y[g] \leq Y/Q, |x[g]| \leq 100$, and $|t[g]| \leq \rho$. Assume further that $\delta, \varepsilon > 0$ are such that

    \[\delta \leq \frac{C_2}{1+(Y/Q)^2} \quad \text{and} \quad \varepsilon < 1/16,\] where $C_2$ is an explicit constant. Then for any $u \in U(\delta), v \in V(\varepsilon, \rho)$, we have the estimates

    \[\frac{y[ugv]}{y[g]} = 1 + O(\delta+\varepsilon), \quad |x[ugv]-x[g]| = O\left(\delta+y[g]^2\delta + y[g]\varepsilon\right), \quad |t[ugv]-t[g]| = O(y[g]\delta + \varepsilon).\]
\end{lemma}

We leave the computations proving \cref{lemma:ugvlemma} to \cref{sec:appendixA}. To estimate the entries of $ugvM_{j, k}$ in turn, we need to be able to bound the expressions for $F_X$ and $F_Y$ as given in \cref{lemma:M-lemma}.

\begin{lemma}\label{lemma:derivativecontrol}
    Let $M$ be a regular element such that $\SW_M(Q, \xi)$ is non-empty, and let $g \in \SW_M(Q, \xi)$. Write \[q_1 = q_1(M) = \max(1, |q(M)|).\]
    \begin{enumerate}[label=(\roman*), ref=\thelemma(\roman*)]
        \item \label[lemma]{item:lemma:derivativecontrol1} Then $|\tau_M(g)| \leq C_3 q_1^{-1}$, where $C_3$ depends on $\xi, \SC$, and $\Gamma$. 
        \item \label[lemma]{item:lemma:derivativecontrol2} If $M$ is good, we have the estimates
        
        \[|F_X(t)| \ll 1, \quad |F_X'(t)| \ll 1\] for any $t$ such that $|t-\tau_M(g)| \leq C_4$, where the implied constants and $C_4$ depend only on $\xi, \Gamma$ and $\SC$, and $F_X$ is as in \cref{lemma:M-lemma}.
    \end{enumerate}
\end{lemma}

\begin{proof}[Proof of \cref{lemma:derivativecontrol}]
    \begin{enumerate}[label=(\roman*), ref=\thelemma(\roman*)]
    \item Since $M$ is regular, the endpoints of $\bc_j$ and $M \bc_k$ are distinct. Therefore, $r(\bc_j, M\bc_k)$ cannot equal $0, 1$ or $\infty$, and so, $q(M)$ cannot equal $\pm 1$ or $\infty$. Let us first consider the case when $|q| \leq \zeta+4$, where \begin{equation}\zeta = \frac{2\xi}{V_\SC}. \label{eq:zetadefinition}\end{equation} By \cite[Lemma 4.5]{marklofwelsh}, we know that there are only finitely many classes $[M]$ with $q(M)$ in this interval, so

    \[\varepsilon = \inf_{\substack{[M] \in \Gamma_{\bc_j} \dom \Gamma / \Gamma_{\bc_k}\\ \text{$M$ regular}\\ |q(M)| \leq \zeta+4}} |1-q(M)^2| > 0.\] Note that this bound implies 

    \[|1\pm q| \geq \frac{\varepsilon}{1+|q|}.\] Let $S = S(g) = \tanh(\tau_M(g)/2)$. Now (for positive and negative $M$)

    \begin{equation*}\left|\frac{F_X(\tau_M(g))}{F_Y(\tau_M(g))}\right| = \left|\frac{1+2qS+S^2}{1-S^2}\right| < \frac{\xi}{V_\SC}, \label{eq:Squotientbound}\end{equation*} which we rearrange into

    \begin{equation}
        |1+2qS+S^2| \leq \frac{\xi}{V_\SC}\left(1-S^2\right).\label{eq:t-boundeq1}
    \end{equation} When $S \to \pm 1$, the right-hand side tends to zero. On the other hand, the left-hand side tends to $2|1\pm q|$, which is at least $2\varepsilon/(1+|q|)$ by the definition of $\varepsilon$. This means $S^2$ must be bounded away from $1$. The bound on the difference of $1$ and $S^2$ can be made effective, but for us it suffices to note that it will depend on $\xi, \SC,$ and $\Gamma$. This proves the bound 

    \[|\tau_M(g)| \ll_{\xi, \Gamma, \SC} q_1(M)^{-1}\] in this case.

    In the case $|q| > \zeta+4$, we first note that \cref{eq:t-boundeq1} implies that

    \begin{equation}|qS| \leq \frac{\xi}{V_{\SC}}+2 = \frac{\zeta+4}{2}. \label{eq:largeqderivativecontrol}\end{equation} By our assumption on $|q|$, this implies $|S| < 1/2$. On the other hand, we have 

    \[|S| \ll_{\xi, \SC} |q|^{-1}.\] Using the integral representation of the hyperbolic arctangent, we find that 

    \[|\tau_M(g)| = 2\int_0^{|S|} \frac{\dee u}{1-u^2} \leq \frac{2|S|}{1-|S|^2} \leq \frac{8}{3}|S| \ll_{\xi, \SC} |q|^{-1}.\]
    
    \item Let us first consider the case when $q(M) < 1$. By \cref{lemma:q<1good}, there are only finitely many such contributing classes $[M]$. Fix such a class and a representative $M$ of that class. Let $K_M$ be the closure of the set of values of $\tau_M(g)$ for which there exists a $g$ in $\SW_M(Q, \xi)$. Note that $|F_X(\tau)| \leq 2\xi V_\SC^{-1}$ for each $\tau \in K_M$. Furthermore, we have

    \[F_X(\tau) = T+q+\frac{1-q(M)^2}{T+q(M)},\] and so as $q(M) \neq \pm 1$, the singularities of $F_X$ are poles. Therefore, by the bound $|F_X(\tau)| \ll 1$, $F_X$ cannot blow up on $K_M$, and so there is a $C_M$ such that $F_X$ and $F'_X$ are both bounded on 

    \[\{\tau \in \bR \colon \operatorname{dist}(\tau, K_M) \leq C_M\}.\] Now we can choose $C_4$ to be $\min C_M/2$. 

    When $q(M) > 1$ and $M$ is positive, let $q^\ast = \arctanh(1/q)$. Now \[F_X(t) = \tanh(q^\ast+t/2)+\tanh(t/2),\] from which the bounds $|F_X(t)|, |F_X'(t)| \leq 2$ for all $t$ follow immediately. 
    \end{enumerate}
\end{proof}

To prove \cref{lemma:mainthickening}, we will first prove the inclusion for the thickening \cref{eq:plusinclusion}. We would like to deduce the inclusion for the thinning, \cref{eq:minusinclusion}, from this by symmetry. However, the neighbourhoods $U(\cdot), V(\cdot, \cdot)$ are not symmetric, so this latter inclusion \cref{eq:minusinclusion} does not directly follow from \cref{eq:plusinclusion} after inversion. Despite this, we can show that they are almost symmetric.

\begin{restatable}{lemma}{fullinversion}\label{lemma:fullinversion}
    Assume that $\delta < 1/300, \varepsilon < 1/6$ and $\rho > 0$. Then we have the following inclusions:

    \begin{enumerate}[label=(\roman*), ref=\thelemma(\roman*)]
        \item $U(\delta)^{-1} \subset U(3\delta)$. 
        \item $V(\varepsilon, \rho)^{-1} \subset V(3\varepsilon, \rho)$.
    \end{enumerate}
\end{restatable}

The proof of the lemma is again purely computational, and consists of estimating the entries of the inverses explicitly. These computations can be found in \cref{sec:appendixA}.

Using these auxiliary results, we can prove the desired thickening lemma. 

\begin{lemma}\label{lemma:mainthickening}
     Let $M \in \Gamma$ be good and let $\delta > 0, Y > 1$ be given, such that $Y^2 \ll Q$. Choose also  

    \[\rho = C_3q_1^{-1}+|t_M|+1,\] for $C_3$ as in \cref{lemma:derivativecontrol}, and let $\varepsilon = \delta/Y$. Fix the neighbourhoods $U(\delta)$ and $V(\varepsilon, \rho)$. Assume that $\delta$ is sufficiently small, namely that 

    \[C_1 \delta < 1/4\] for a constant $C_1$ depending on $\xi, \Gamma$ and $\SC$, and define $\delta_1 = 1+2C_1\delta$ and $\delta_2 = 1+2C_1(1+V_\SC/\xi)\delta$. Then we have the inclusions

    \begin{equation}\label{eq:plusinclusion}\SW_M(Q, \xi; Y)^+ \subset \SW_M(\delta_1 Q, \delta_2\xi; 2Y)\end{equation} and

    \begin{equation}\label{eq:minusinclusion}\SW_M(Q, \xi; Y) \subset \SW_M(\delta_1 Q,\delta_2\xi; 2Y)^-.\end{equation}
\end{lemma}

\begin{proof}
    Throughout the proof $C_1 > 0$ denotes a constant depending on $\xi, \Gamma$ and $\SC$, whose value can change from line to line. The same convention holds for the notation $\ll$. Let $\delta$ be as in the statement of the lemma, and let us write $\delta_0 = C_1 \delta$. We will repeatedly use the elementary observations that 

    \begin{equation}\frac{1}{1+2\delta_0} \leq 1 - \delta_0 \quad \text{and} \quad \frac{1}{1-\delta_0} \leq 1 + 2\delta_0\label{eq:elementaryobservations}\end{equation} thanks to the fact that $\delta_0 < 1/2$.
    
    Let us first prove the inclusion \begin{equation}
        \SW^+_M(Q, \xi; Y) \subset \SW_M(\delta_1 Q, \delta_2 \xi; 2Y) \label{eq:plusinclusion1}.
    \end{equation} Choose the neighbourhoods $U(\delta)$ and $V(\varepsilon, \rho)$ as in the statement of the lemma, making sure that $\delta$ is smaller than $C_2$, where $C_2$ is as in \cref{lemma:ugvlemma}. Furthermore, note that by \cref{item:lemma:derivativecontrol1}, these choices of $\delta, \varepsilon$ and $\rho$ satisfy the conditions of \cref{lemma:ugvlemma}.
    
    We need to verify that the following conditions hold:
\begin{align}
\conditionrow{eq:thickeningcondition1}
  &\qquad \frac{2Y}{\delta_1 Q} > y[ugv] > \frac{1}{\delta_1 Q}, \notag\\\conditionrow{eq:thickeningcondition2} \label{eq:conditionsystem}
  &\qquad  y[ugv M_{j, k}] > \frac{1}{\delta_1 Q}, \\\conditionrow{eq:thickeningcondition3}
  &\qquad \left|x[ugv]-x[ugvM_{j, k}]\right| < \frac{\delta_2 \xi}{\delta_1 Q V_\SC}. \notag
\end{align} For \cref{eq:thickeningcondition1} in \cref{eq:conditionsystem}, \cref{lemma:ugvlemma} gives directly that 

    \[y[ugv] > y[g](1-C_1 \delta) > \frac{1-C_1 \delta}{Q},\] which by our first elementary observation in \cref{eq:elementaryobservations} yields

    \[y[ugv] > \frac{1}{(1+2\delta_0)Q}.\] Arguing similarly for the upper bound, we obtain \cref{eq:thickeningcondition1}. For \cref{eq:thickeningcondition2}, using the notation of \cref{lemma:derivativecontrol}, we have the identity

    \[F_Y'(t) = -\frac{F_X(t) F_Y(t)}{2},\] so \[\frac{\dee}{\dee t} \log F_Y(t) = -\frac{F_X}{2}.\] Integrating, we find that  

    \[\log \frac{F_Y(\tau_M(ugv))}{F_Y(\tau_M(g))} = -\frac{1}{2}\int^{\tau_M(ugv)}_{\tau_M(g)} F_X(t) \intdee t.\] Applying the mean value theorem to estimate the integral, we see that

    \begin{equation}\left|\log \frac{F_Y(\tau_M(ugv))}{F_Y(\tau_M(g))}\right| \leq \frac{1}{2}\left(\max_{\tau \in I} |F_X(\tau)|\right) \left|\tau_M(ugv)-\tau_M(g)\right|, \label{eq:logboundforFY}\end{equation} where $I$ is the interval with endpoints $\tau_M(g)$ and $\tau_M(ugv)$. Note that for good $M$, we can choose $\delta$ sufficiently small such that $F_Y$ is positive on $I$. Using \cref{lemma:ugvlemma} to estimate the length of this interval, we find that

    \[|\tau_M(g)-\tau_M(ugv)| \leq C_1(y[g]\delta + \varepsilon).\] If needed, we make $\delta$ smaller so that 
    
    \[C_1(y[g] \delta+\varepsilon) < C_4,\] where $C_4$ is as in \cref{item:lemma:derivativecontrol2}. Then, we can bound the right-hand side of \cref{eq:logboundforFY} by

    \[\left|\log \frac{F_Y(\tau_M(ugv))}{F_Y(\tau_M(g))}\right| \ll C_1 y[g] \delta +\varepsilon.\] After exponentiating, we obtain \[\frac{F_Y(\tau_M(ugv))}{F_Y(\tau_M(g))}= 1 + O(y[g]\delta+\varepsilon).\] Using this to bound $y[ugvM_{j, k}]$ yields 

    \[\frac{y[ugvM_{j, k}]}{y[gM_{j, k}]} = \frac{y[ugv]}{y[g]}\frac{F_Y(\tau_M(ugv))}{F_Y(\tau_M(g))}  = 1+O(y[g]\delta+\varepsilon+\delta),\] from which \cref{eq:thickeningcondition2} follows by arguing in the same way as for \cref{eq:thickeningcondition1}. For \cref{eq:thickeningcondition3} in \cref{eq:conditionsystem}, by \cref{item:lemma:derivativecontrol2} and the mean value theorem, we have the estimate

    \[|F_X(\tau_M(ugv))-F_X(\tau_M(g))| \ll y[g]\delta+\varepsilon.\] Now

    \begin{align}\big|&x[ugvM_{j, k}]-x[ugv]-x[gM_{j, k}]+x[g]\big|\notag\\ &=\left|\frac{y[ugv]}{2} F_X(\tau_M(ugv)) - \frac{y[g]}{2}F_X(\tau_M(g))\right| \notag\\ &\ll \delta y[g]|F_X(\tau_M(g))| + \frac{y[ugv]}{2}\left|F_X(\tau_M(ugv))-F_X(\tau_M(g))\right|. \label{eq:triangleinequality}\end{align} We estimate the second term in \cref{eq:triangleinequality} as at most \[\frac{C_1 Y^2 \delta}{Q^2}+\frac{\delta}{Q} \ll C_1 \frac{\delta}{Q}.\] For the first term, as $g \in \ST_M(Q, \xi; Y)$, we know \[\frac{y[g]}{2}|F_X(\tau_M(g))| = \left|x[gM_{j, k}]-x[g]\right| < \frac{\xi}{V_\SC Q},\] so this term is of order at most $O(\delta/Q)$. Combining these bounds, we obtain that

    \[|x[ugvM_{j, k}]-x[ugv]-x[gM_{j, k}]+x[g]| \leq C_1 \frac{\delta}{Q},\] which we rearrange into

    \[|x[ugvM_{j, k}]-x[ugv]| \leq \frac{\xi}{V_{\SC} Q} + C_1 \frac{\delta}{Q}.\] We therefore want to choose $\delta_2$ such that

    \[\frac{\delta_2\xi}{V_{\SC} \delta_1 Q} \geq \frac{\xi}{V_{\SC} Q} + C_1 \frac{\delta}{Q}.\] Solving this for $\delta_2$ and using the assumption $\delta_0 < 1/2$, we find that we can choose

    \[\delta_2 =1+2\left(\frac{V_\SC}{\xi} + 1\right)\delta_0.\]

    The second inclusion \cref{eq:minusinclusion} follows from the proof of the first inclusion \cref{eq:plusinclusion}. Let $g \in \SW_M(Q, \xi; Y)$. Now, we want to show that for any $u \in U(\delta), v \in V(\varepsilon, \rho)$, $u^{-1}gv^{-1} \in \SW_M(\delta_1 Q, \delta_2 \xi; 2Y)$. However, this follows directly from our proof of the first inclusion $\cref{eq:plusinclusion}$ after noting that $u^{-1} \in U(3\delta)$ and $v^{-1} \in V(3\varepsilon, \rho)$ and enlarging the constant $C_1$ by a factor of 3. 
\end{proof}

\section{Equidistribution inside the set \texorpdfstring{\(\SR_M(Q, \xi)\)}{RM(Q, xi)}}\label{sec:equidistributionoflattice}

The purpose of this section is to prove the equidistribution of the lattice $\Gamma_\infty \dom \Gamma$ within the set $\SR_M(Q, \xi)$, where $\SR_M(Q, \xi)$ is as in \cref{eq:setRdefinition}. However, before proving \cref{prop:equidistributionintro}, we need to introduce the density function $f_M$, mentioned in the introduction, see \cref{eq:fulldensitynotation}. For our purposes, we will define $f_M$ by the integral equation

\begin{equation}\int_0^\zeta f_M(z) \frac{\dee z}{z^2} = \frac{1}{Q} \Vol \SR_M(Q, \xi),\label{eq:definitionoff_M}\end{equation} where $\zeta = 2\xi/V_\SC$. For a more detailed analysis of this density function, see \cite[Proposition 4.4]{marklofwelsh}. Our function $f_M(z)$ in their notation is equal to \[2H_\pm(q(M), z/2, z/2) + 2H_\pm(q(M), -z/2, -z/2).\] To prove \cref{prop:equidistributionintro}, we require two estimates on the size of $f_M$. 

\begin{lemma}\label{lemma:volumeboundf_M}\begin{enumerate}[label=(\roman*), ref=\thelemma(\roman*)]
    \item \label[lemma]{item:lemma:volumeboundf_Mpart1}Let $M$ be a regular element in $\Gamma$. Then we have the bound

\[\int_0^\zeta f_M(z) \frac{\dee z}{z^2} \ll \frac{1}{q_1^2},\] where the implied constant depends on $\xi, \SC$ and $\Gamma$.

\item \label[lemma]{item:lemma:volumeboundf_Mpart2} Let $M$ be as before, and let $\eta = 1+\varepsilon$ for $\varepsilon > 0$. Then we have the short-interval estimate

\[\int_{\zeta/\eta}^\zeta f_M(z) \frac{\dee z}{z^2} \ll \frac{\varepsilon}{q_1^2}.\]
\end{enumerate}
\end{lemma}

\begin{proof}

For both parts, it is easier to work with $\ST_M(Q, \xi)$ instead of $\SR_M(Q, \xi)$, as we have explicit coordinate expressions in this set. Furthermore, as we are only concerned with the volumes of the sets $\SR_M(Q, \xi)$, we can work directly with regular classes instead of regular elements. \begin{enumerate}[label=(\roman*), ref=\thelemma(\roman*)]
    \item We know there are only finitely many classes $[M]$ with $q([M]) < 1$ and $\SR_M(Q, \xi)$ non-empty, by \cref{lemma:q<1good}. Therefore, applying \cref{item:lemma:derivativecontrol1} and integrating in $NAH$ coordinates yields the bound. In the case $q > 1$, we can assume that $M$ is positive. Then $y_{g \bc_j} > y_{g M \bc_k}$ by the definition of the sign of $M$, and therefore by \cref{lemma:crossratiotops}, we must have

     \[y_{g \bc_j} \gg \frac{q}{Q}.\] Integrating in the $NAH$ coordinates using this bound, and the bound on the $t$-coordinate then proves the lemma. 
     \item Note that if $M$ is bad, we can instead work with $M^{-1}$, as \[\Vol \SR_{j, k, M}(Q, \xi) = \Vol \SR_{k, j, M^{-1}}(Q, \xi).\] We can therefore assume without loss of generality that $M$ is good. Explicitly integrating, we can compute that

     \[\Vol \SR_M(Q, \xi) = Q \int_{\{F_Y(t) > 0\}} \left(\min(1, F_Y(t)/2) - \frac{|F_X(t)|}{\zeta}\right)_+ \intdee t,\] where $(\cdot)_+ = \max(0, \cdot)$. To prove the lemma, we need to bound 

     \[\int_{\{F_Y(t) > 0\}} \left(\min(1, F_Y(t)/2)- \frac{|F_X(t)|}{\zeta}\right)_+ - \left(\min(1, F_Y(t)/2) - \eta\frac{|F_X(t)|}{\zeta}\right)_+ \intdee t\] to be of order at most $\varepsilon q_1^{-2}$. We can apply the same argument as in \cref{item:lemma:derivativecontrol1} to deduce from the condition that \[\frac{F_Y(t)}{2} > \frac{|F_X(t)|}{\zeta}\] that the length of the $t$-interval where the integrand is non-zero is at most $C_3 q_1^{-1}$. For the integrand itself, we have the estimate

     \begin{equation}\left(\min(1, F_Y(t)/2)- \frac{|F_X(t)|}{\zeta}\right)_+ - \left(\min(1, F_Y(t)/2) - \eta\frac{|F_X(t)|}{\zeta}\right)_+ \leq (\eta-1) \min(1, F_Y(t)/2) \label{eq:terriblebound}\end{equation} whenever $\min(1, F_Y(t)/2) > |F_X(t)|/\zeta$. We will now use the fact that $M$ is good. When $q < 1$, we can use the bound that $\min(1, F_Y(t)/2) \leq 1$ with the fact that there are finitely many such classes $[M]$. For positive $M$ with $q > 1$, we can verify the inequality \[F_Y(t) \leq \frac{2}{q}.\] Combining this with the fact that the $t$-interval has length $O(q_1^{-1})$ proves the desired estimate. 
\end{enumerate}\vspace{-2pc}
\end{proof} Note that the same basic idea as in the proof of \cref{item:lemma:volumeboundf_Mpart1} works to prove the estimate

\begin{equation}
    \label{eq:volumedifferencebound} \Vol \SR_M(Q, \xi; Y) = \Vol \SR_M(Q, \xi) + O_{\xi, \Gamma, \SC}(Q/Y). 
\end{equation} \cref{item:lemma:derivativecontrol1} means that the $t$-coordinates of $g \in \SR_M(Q, \xi)$ lie in a compact interval. We can therefore just integrate in the $NAH$ coordinates to obtain \cref{eq:volumedifferencebound}.

We will now prove \cref{prop:equidistributionintro}.

\equidistributionprop*

We introduce the notation for the proof of \cref{prop:equidistributionintro}. Fix $\delta, Y$, and the neighbourhoods $U = U(\delta), V = V(\varepsilon, \rho)$ as in \cref{lemma:mainthickening}. Define the sets \begin{equation}\SW_1 = \SW_M(Q, \xi; Y) \quad \text{and} \quad \SW_2 = \SW_M(Q/\delta_1, \xi/\delta_2; Y/2),\label{eq:equidistributionsets}\end{equation} so that by our choices of the parameters, we have $\SW^+_2 \subset \SW_1$. Given a compactly supported bounded function $f$ on $G$, we write $F$ for the function on $(G/\Gamma) \times (G/\Gamma)$ given by (we set aside possible convergence issues)

\[F(g, h) = \sum_{\gamma \in \Gamma} f(g \gamma h^{-1}).\] Now, let $\nu$ be a non-negative smooth weight function supported on $(-2, 2)$ satisfying the conditions

\[\sum_{k \in \bZ} \nu(x+k) = 1, \quad \text{and} \quad \|\nu'\|_\infty \leq 1.\] We will also write $\nu(g)$ for $\nu(x[g])$. Define the function \begin{equation}f_1 = \begin{cases}g \mapsto \nu(x[g]) \bone_{\SW_1}(g) & \text{when $g \in G^\ast$}\\
0 & \text{otherwise}
\end{cases} \label{eq:periodizedindicatordefn}\end{equation} We will also define $f_2$ and $f_2^+$ analogously, but with the sets $\SW_2$ and $\SW_2^+$ instead of the set $\SW_1$. The vital observation is that 

\begin{align*}F_1(e, g_{\bc_j}^{-1}) &= \sum_{\gamma \in \Gamma} \nu(x[\gamma g_{\bc_j}]) \bone_{\SW_1}(\gamma g_{\bc_j})\\ &= \sum_{\gamma \in \Gamma_\infty \dom \Gamma} \bone_{\ST_1}(\gamma g_{\bc_j})\\ &= \#\left((\Gamma_\infty \dom \Gamma) \cap \SR_M(Q, \xi; Y)\right).\end{align*} We combine this with the inequality $F_2^+ \leq F_1$ to reduce the problem to estimating $F_1(e, g_{\bc_j}^{-1})$ against averages of $F_2$ in a small neighbourhood around $(e, g_{\bc_j}^{-1})$.

\begin{proof}[Proof of \cref{prop:equidistributionintro}]
    We will first show the lower bound 
    
    \begin{equation}
        \frac{\Vol \ST_M(Q, \xi)}{\Vol G /\Gamma} - O\left(Q^{(13+2\Theta)/14}q_1^{-9/7}\right) \leq F_1(e, g_{\bc_j}^{-1})\label{eq:lowerboundequidistribution},
    \end{equation} which implies the lower bound claimed by the proposition.
    
    Let us assume that $M$ is good. Let $\delta, Y, \varepsilon$ and $\rho$, along with the neighbourhoods $U(\delta)$ and $V(\varepsilon, \rho)$ be chosen as in \cref{lemma:mainthickening}. Let also $\SW_1$ and $\SW_2$ be as in \cref{eq:equidistributionsets}, with $\ST_1, \ST_2$ the corresponding projections to $\Gamma_\infty \dom G$. Furthermore, let $\SR_1$ and $\SR_2$ be the translations of the sets $\ST_1, \ST_2$ by $g_{\bc_j}^{-1}$ on the right. Finally, let $f_1, f_2, f_2^+$ be as in \cref{eq:periodizedindicatordefn}, and let $F_1, F_2, F_2^+$ be the associated automorphic kernels.
    
    To define the desired averages of $F_2$, we write $\psi_U, \psi_V$ for bump functions of unit mass supported on the neighbourhoods $U$ and $V$ respectively. We project these bump functions onto $G/\Gamma$ by defining

    \[\Psi_U(g) = \sum_{\gamma \in \Gamma} \psi_U(g \gamma), \quad \Psi_{V}(g) = \sum_{\gamma \in \Gamma} \psi_{V}(g \gamma).\] As $\SW_2^+ \subset \SW_1$, we have \begin{equation}F^+_2(g, h) \leq F_1(g, h) \label{eq:trivinclusion}\end{equation} for all $g$ and $h$ in $G^\ast$. To average our functions over the neighbourhood $U \cdot (e, g_{\bc_j}^{-1}) \cdot V$, we need to move the bump function $\psi_V$ to be supported around $g_{\bc_j}^{-1}$ instead of around the identity. Thus, we define $\psi_j(g) = \psi_V(g g_{\bc_j})$, and the corresponding kernel \[\Psi_j(g) = \sum_{\gamma \in \Gamma} \psi_j(g \gamma).\] Now, our desired average is given by

    \begin{align}\gen{F_2, \Psi_U \otimes \Psi_{j}} &= \int_{G /\Gamma} \int_{G / \Gamma} F_2(g, h) \Psi_U(g) \Psi_{j}(h) \intdee g \intdee h \notag\\
    &=\sum_{\gamma \in \Gamma} \int_G \int_G \nu(g \gamma h^{-1}) \bone_{\SW_2}(g \gamma h^{-1}) \psi_U(g) \psi_{j}(h) \intdee g \intdee h \notag\\
    &= \sum_{\gamma \in \Gamma} \int_G \int_G \nu(g \gamma g_{\bc_j} h^{-1}) \bone_{\SW_2}(g\gamma g_{\bc_j} h^{-1})\psi_U(g) \psi_V(h) \intdee g \intdee h,\label{eq:unfoldedinnerproduct}
    \end{align} where in the second line, we unfolded both integrals, and in the third line, we made the change of variable $h \mapsto h g_{\bc_j}^{-1}$. Now, the integrand in \cref{eq:unfoldedinnerproduct} is non-zero only when $g \in U$ and $h \in V$, so we can apply \cref{lemma:ugvlemma} and use the mean value theorem to find that

    \begin{equation}\nu(g\gamma g_{\bc_j} h^{-1})\leq \nu(\gamma g_{\bc_j}) + \|\nu'\|_\infty\left|x[g \gamma g_{\bc_j} h^{-1}] - x[\gamma g_{\bc_j}]\right| \leq \nu(\gamma g_{\bc_j}) + C\delta \label{eq:nuderivative}\end{equation} whenever the integrand is non-zero (we write $C$ for a constant whose value can change from line to line). On the other hand, if $x[\gamma g_{\bc_j}] \notin (-3, 3)$, then $\nu(g \gamma g_{\bc_j} h^{-1}) = 0$, making the integrand zero. Using this observation and substituting \cref{eq:nuderivative} into \cref{eq:unfoldedinnerproduct}, we find that

    \begin{align}
        \gen{F_2, \Psi_U \otimes \Psi_j} &\leq \begin{aligned}[t]&\sum_{\gamma \in \Gamma} \int_G \int_G \nu(\gamma g_{\bc_j}) \bone_{\SW_2}(g\gamma g_{\bc_j} h^{-1})\psi_U(g) \psi_V(h) \intdee g \intdee h\\ &+ C\delta\sum_{\substack{\gamma \in \Gamma\\ x[\gamma g_{\bc_j}] \in (-3, 3)}} \int_G \int_G \bone_{\SW_2}(g\gamma g_{\bc_j} h^{-1})\psi_U(g) \psi_V(h) \intdee g \intdee h. \end{aligned}
    \label{eq:unfoldedestimated}\end{align}
    Let us write $I_1$ and $I_2$ for the first and second terms on the right-hand side of \cref{eq:unfoldedestimated} respectively. For $I_1$, the integrand is non-zero only if

    \[g \gamma g_{\bc_j} h^{-1} \in \SW_2\] for $g \in U$ and $h \in V$, which by definition means that $\gamma g_{\bc_j} \in \SW^+_2$ (to be precise, $\gamma g_{\bc_j}$ lies in a slightly different thickening of $\SW_2$, namely one with $U(3 \delta)$ on the left; this only changes constants in the estimates). This allows us to bound $I_1$ as

    \begin{align}I_1 &\leq \sum_{\gamma \in \Gamma} \int_G \int_G \nu(\gamma g_{\bc_j}) \bone_{\SW^+_2}(\gamma g_{\bc_j}) \psi_U(g) \psi_V(h) \intdee g \intdee h \notag\\
    &\leq \sum_{\gamma \in \Gamma_\infty \dom \Gamma} \, \, \sum_{k \in \bZ} \int_G \int_G \nu(n(k)\gamma g_{\bc_j}) \bone_{\SW^+_2}(n(k)\gamma g_{\bc_j}) \psi_U(g) \psi_V(h) \intdee g \intdee h \notag\\
    &\leq F_1(e, g_{\bc_j}^{-1}),
    \end{align} where the final inequality follows from the inclusion $\SW_2^+ \subset \SW_1$. For the second term on the right-hand side of \cref{eq:unfoldedestimated}, $I_2$, we use the same argument to arrive at 

    \[I_2 \leq C\delta F_1(e, g_{\bc_j}^{-1}),\] and so we obtain \begin{equation}\gen{F_2, \Psi_U \otimes \Psi_j} \leq (1+C\delta)F_1(e, g_{\bc_j}^{-1}).\label{eq:trivialunfoldingbound}\end{equation} On the other hand, we can unfold the double integral in the inner product as follows: 

    \begin{align}
    \gen{F_2, \Psi_U \otimes \Psi_{j}} &= \int_{G / \Gamma} \int_{G/\Gamma} F_2(g, h) \Psi_U(g) \Psi_{j}(h) \intdee h \intdee g \notag\\
    &= \sum_{\gamma \in \Gamma} \int_{G / \Gamma} \int_{G / \Gamma} f_2(g \gamma h^{-1}) \Psi_U(g) \Psi_{j}(h) \intdee h \intdee g \notag\\
    &= \int_{G} \int_{G / \Gamma} f_2(g h^{-1}) \Psi_U(g) \Psi_{j}(h) \intdee h \intdee g \notag\\
    &= \int_G f_2(g) \gen{\Psi_U, \pi(g).\Psi_{j}}_{G/\Gamma} \intdee g, \label{eq:differentunfolding}
\end{align} where $\pi$ denotes the left regular representation on $L^2(G / \Gamma)$. Using known Sobolev estimates for matrix coefficients \cite[§9.1.2]{venkatesh}, we obtain for any $\varepsilon > 0$,

\begin{equation*}\gen{\Psi_U, \pi(g).\Psi_j} = \frac{1}{\Vol G / \Gamma} + O_{\varepsilon}\left(\|g\|^{-1+2\Theta} (\SSS \Psi_U \SSS \Psi_{j})^{1/2+\varepsilon}(\|\Psi_U\|_2 \|\Psi_j\|_2)^{1/2-\varepsilon}\right).\end{equation*} Here the $\SSS$ are the first-order Sobolev norms of $\mathfrak{sl}_2$. We will write \[S(U, V, j) = (\SSS \Psi_U \SSS \Psi_j)^{1/2+\varepsilon}(\|\Psi_U\|_2 \|\Psi_j\|_2)^{1/2-\varepsilon}.\]We will discuss these Sobolev norms later. Substituting this matrix coefficient estimate into \cref{eq:differentunfolding} and using the inequality \cref{eq:trivialunfoldingbound}, we obtain

\begin{equation}\frac{1}{\Vol G/\Gamma} \int_G f_2(g) \intdee g - O_\varepsilon\left(\int_G f_2(g)\|g\|^{-1+2\Theta} S(U, V, j) \intdee g\right) \leq (1+C\delta)F_1(e, g_{\bc_j}^{-1}) \label{eq:mainanderrorterm}\end{equation} Let us first analyse the main term in \cref{eq:mainanderrorterm}. Folding the integral, we find that

\begin{align*}
    \frac{1}{\Vol G/\Gamma} \int_G f_2(g) \intdee g &= \frac{1}{\Vol G/\Gamma} \Vol \ST_2.
\end{align*} We wish to compare the volumes of the sets $\ST_2$ and $\ST_1$. Firstly, recall that removing the $Y$-truncation of the set $\ST_M(Q, \xi; Y)$ incurs an error of at most $O(Q/Y)$ by \cref{eq:volumedifferencebound}. Now, we can estimate the volume of $\ST_2$ as 

\[\Vol \ST_2 = \Vol \ST_M(Q/\delta_1, \xi/\delta_2; Y/2) = \Vol \ST_M(Q/\delta_1, \xi/\delta_2) + O(Q/Y).\] We express the volume of $\ST_2$ in terms of its volume density function as

\[\Vol \SR_M(Q/\delta_1, \xi/\delta_2) = \frac{Q}{\delta_1} \int_0^{\zeta/\delta_2} f_M(z) \frac{\dee z}{z^2},\] where we write $\zeta = 2\xi/V_\SC$. Making $\delta$ smaller so that $2\delta$ and $2C_1\delta$ (where $C_1$ is as in \cref{lemma:mainthickening}) are both less than $1/2$, we have

\[\frac{Q}{\delta_1} = Q(1-O(\delta)), \quad \frac{\zeta}{\delta_2} = \zeta(1-O(\delta)),\] where the implied constants in both depend on $\xi, \Gamma$ and $\SC$. Comparing this to \[\Vol \ST_1 = \Vol \ST_M(Q, \xi; Y),\] we find that 

\begin{equation}
    \Vol \ST_M(Q, \xi) - \Vol \ST_M(Q/\delta_1, \xi/\delta_2) \ll_{\xi, \Gamma, \SC} Q \int_{\zeta/\delta_2}^{\zeta} f_M(z) \frac{\dee z}{z^2} + Q\delta \int_0^{\zeta/\delta_2} f_M(z) \frac{\dee z}{z^2}. \label{eq:volumedifference}
\end{equation} We can bound both terms on the right-hand side of \cref{eq:volumedifference} by using \cref{lemma:volumeboundf_M}, which yields

\[\Vol \ST_M(Q, \xi) - \Vol \ST_M(Q/\delta_1, \xi/\delta_2) \ll_{\xi, \Gamma, \SC} \frac{Q\delta}{q_1^2}.\] We can substitute this into \cref{eq:mainanderrorterm} to obtain

\begin{equation}
    \frac{\Vol \ST_M(Q, \xi)}{\Vol G/\Gamma} - O\left(\frac{Q\delta}{q_1^2} + \frac{Q}{Y} + \int_G f_2(g)\|g\|^{-1+2\Theta} S(U, V, j) \intdee g\right) \leq (1+C\delta) F_1(e, g_{\bc_j}^{-1}). \label{eq:mainanderrortermsanstruncation}
\end{equation}

To estimate the integral inside the error term in \cref{eq:mainanderrortermsanstruncation}, we start by computing the Sobolev norms of $\Psi_U$ and $\Psi_{j}$. Let $X_1, X_2, X_3$ be the standard basis of $\mathfrak{sl}_2$, given by

\[X_1 = \begin{pmatrix}
    0 & 1\\ 0 & 0
\end{pmatrix}, \quad X_2 = \begin{pmatrix}
    0 & 0\\ 1 & 0
\end{pmatrix}, \quad X_3 = \begin{pmatrix}
    1 & 0\\ 0 & -1
\end{pmatrix}.\] The Sobolev norm is defined as 

\[\SSS \psi = \|\psi\|_{L^2(G)} + \sum_{j = 1}^3 \left\|X_j . \psi\right\|_{L^2(G)},\] where we write $X_j . \psi$ for the action of $X_j$ as a vector field on the smooth function $\psi$. These differential operators descend to the quotient $G / \Gamma$, so that the Sobolev norm for functions in the quotient $G / \Gamma$ is given by  

\[\SSS \Psi = \|\Psi\|_{L^2(G /\Gamma)} + \sum_{j=1}^3 \left\|X_j. \Psi\right\|_{L^2(G/\Gamma)}.\]

The one-parameter subgroups $N, A, H, N_+, N_-$ are generated by the following elements of the Lie algebra $\mathfrak{sl}_2$

\begin{align*}n(x) = \exp\left(x \cdot X_1\right), \quad& n_+(b) = \exp(b \cdot (X_3+X_2-X_1)), \quad n_-(a) = \exp(a \cdot (X_3+X_1-X_2))\\ a(y) &= \exp\left(\frac{\log y}{2} \cdot X_3\right), \quad h(t) = \exp\left(t\frac{X_1 + X_2}{2}\right).\end{align*} We can therefore define Sobolev norms $\SSS_1, \SSS_2$ equivalent to $\SSS$ (for smooth functions defined in a neighbourhood of the identity) in terms of either the $NAH$ or $N_- H N_+$ coordinates. To go from $\psi_U$ and $\psi_j$ to their automorphized counterparts, note that, for a sufficiently small $\delta$ depending only on the group $\Gamma$, the sum

\[\sum_{\gamma \in \Gamma} \psi_U(g \gamma)\] contains at most one non-zero summand, and so $\SSS \psi_U = \SSS \Psi_U$ for sufficiently small $\delta$. This can be repeated for $\Psi_j$, and so we can compute the Sobolev norms of $\Psi_U, \Psi_j$ (and $\Psi_V$) without having to make any changes of variable. A simple computation shows that $\Vol U \asymp \delta^3$. Furthermore, the length of $U$ in the directions of $N, A$ and $H$ is $\asymp \delta$. Therefore, we can construct the bump $\psi_U$ such that for $\delta$ sufficiently small, we have 

\[\SSS \Psi_U \ll \delta^{-1} \frac{1}{\Vol(U)^{1/2}} = \delta^{-5/2}.\] For $\Psi_j$, we note that $\SSS \psi_V = \SSS \psi_j$. We can again choose $\delta$ such that $\SSS \Psi_j = \SSS \Psi_V$. Firstly, we have \[\Vol V  \asymp \delta^{3} Y^{-3} e^{-4|t_M| - 4C_3/q_1}.\] Furthermore, the nilpotent directions of $V$ are of length $\delta Y^{-1} e^{-2|t_M|-2C_3/q_1}$, and so we can compute that
\[\SSS \Psi_V \ll \delta^{-1}Y e^{2|t_M|+2C_3/q_1} \frac{1}{\Vol(V)^{1/2}} \ll \delta^{-5/2} Y^{5/2} e^{4|t_M|+4C_3/q_1}.\] Using these estimates, we compute 

\begin{align*}S(U, V, j) &= (\SSS \Psi_U \SSS \Psi_{j})^{1/2+\varepsilon}(\|\Psi_U\|_2 \|\Psi_j\|_2)^{1/2-\varepsilon}\\ &\ll \delta^{-4-2\varepsilon}Y^{2+\varepsilon}e^{(3+2\varepsilon)|t_M| + (3+2\varepsilon) \frac{C_3}{q_1}}\\
&\ll_{\xi, \Gamma, \SC, \varepsilon} \delta^{-4-2\varepsilon} Y^{2+\varepsilon} e^{4|t_M|},
\end{align*} so we can estimate

\begin{equation}\int_G f_2(g) \|g\|^{-1+2\Theta} S(U, V, j) \intdee g \ll_{\xi, \Gamma, \SC} \delta^{-4-2\varepsilon} Y^{2+\varepsilon} e^{4|t_M|} \int_G f_2(g) \|g\|^{-1+2\Theta} \intdee g. \label{eq:errortermsimplified}\end{equation} To estimate this final integral, note that for $g \in G^\ast$, we have $y[g]^{-1} = d^2-c^2 \leq d^2+c^2 \leq \|g\|^2$. We therefore have the inequality

\begin{equation}\int_G f_2(g) \|g\|^{-1+2\Theta} \intdee g \ll \int_{\Gamma_\infty \dom G^\ast} \bone_{\ST_1}(g) y[g]^{1/2-\Theta}\intdee g. \label{eq:movetoTM}\end{equation} To estimate the right-hand side of \cref{eq:movetoTM}, we express the region $\ST_M(Q, \xi)$ in the $NAH$ coordinates. After shifting the $t$-coordinate, we find that \cref{eq:movetoTM} takes the form

\begin{equation}
    \int_0^\infty \int_\bR \bone\left\{\frac{1}{Q} < y < \frac{Y}{Q}\right\} \bone\left\{\frac{y}{2} F_Y(t) > \frac{1}{Q}\right\} \bone\left\{\frac{y}{2}|F_X(t)| < \frac{\xi}{V_\SC Q}\right\} y^{1/2-\Theta} \intdee t\frac{\dee y}{y^2}. \label{eq:integralwithbones}
\end{equation} We recall from the proof of \cref{lemma:derivativecontrol} that the conditions

\[\frac{y}{2} F_Y(t) > 1/Q \quad \text{and} \quad \frac{y}{2}|F_X(t)| < \frac{\xi}{V_\SC Q}\] imply that $|t| \leq C_3 q_1^{-1}$ for good $M$. Therefore, for all $t \in \bR$, we have the inequality

\[\bone\left\{\frac{y}{2} F_Y(t) > \frac{1}{Q}\right\} \bone\left\{\frac{y}{2}|F_X(t)| < \frac{\xi}{V_\SC Q}\right\} \leq \bone\left\{|t| \leq C_3 q_1^{-1}\right\},\] which we can substitute in \cref{eq:integralwithbones}. Integrating, we find that 

\[\int_G f_2(g) \|g\|^{-1+2\Theta}\intdee g \ll_{\xi, \Gamma, \SC} q_1^{-1} Q^{1/2+\Theta}.\] Using this, we find that the left-hand side of \cref{eq:errortermsimplified} can be bounded by

\[\int_G f_2(g) \|g\|^{-1+2\Theta} S(U, V, j)\intdee g\ll \delta^{-4-2\varepsilon} Y^{2+\varepsilon} e^{4|t_M|} q_1^{-1} Q^{1/2+\Theta},\] which we substitute into \cref{eq:mainanderrortermsanstruncation} to obtain

\begin{equation}\frac{\Vol \ST_M(Q, \xi)}{\Vol G/\Gamma} -O_{\xi, \Gamma, \bc, \varepsilon}\left(\frac{Q}{Y}+\frac{Q\delta}{q_1^2}+ \delta^{-4-2\varepsilon} Y^{2+\varepsilon} e^{4|t_M|} q_1^{-1} Q^{1/2+\Theta}\right) \leq (1+C\delta)F_1(e, g_{\bc_j}^{-1}). \label{eq:maintermanderrortermcollatederror}\end{equation} Dividing throughout by $1+C\delta$, we introduce an additional error term of $\delta \Vol \SR_M(Q, \xi)$. Using \cref{item:lemma:volumeboundf_Mpart1}, we can estimate this as 

\[\delta \Vol \ST_M(Q, \xi) \ll \frac{Q\delta}{q_1^2}.\] Substituting this into \cref{eq:maintermanderrortermcollatederror}, we obtain

\begin{equation}
    \frac{\Vol \ST_M(Q, \xi)}{\Vol G/\Gamma} -O_{\xi, \Gamma, \bc, \varepsilon}\left(\frac{Q}{Y}+\frac{Q\delta}{q_1^2}+ \delta^{-4-2\varepsilon} Y^{2+\varepsilon} e^{4|t_M|} q_1^{-1} Q^{1/2+\Theta}\right) \leq F_1(e, g_{\bc_j}^{-1}). \label{eq:mainanderrortermfinal}
\end{equation} To control the size of $e^{|t_M|}$, recall from \cref{rem:moduloremark} that we can multiply $M$ by a suitable element in the stabiliser $\Gamma_{\bc_j}$ so that $t_M \in [-\ell(\bc_j), \ell(\bc_j)]$. Doing this does not change the volume of $\ST_M(Q, \xi)$ or the size of the intersection \[(\Gamma_\infty \dom \Gamma)g_{\bc_j} \cap \ST_M(Q, \xi).\] The $e^{t_M}$-term can therefore be absorbed into the implied constant. Finally, we choose

\[Y \asymp Q^{\frac{1-2\Theta}{6}} \delta^{\frac{4}{3}-\varepsilon} q_1^{1/3}\quad \text{and} \quad \delta \asymp Q^{\frac{-1+2\Theta}{14}} q^{5/7}_1\] which balances the error terms and yields the lower bound as in the proposition. This proves \cref{eq:lowerboundequidistribution} for good $M$. To prove the upper bound for good $M$, we repeat the argument for the lower bound, but with the thinning $\SW^-_M(Q, \xi; Y)$ instead. The argument is almost identical to the proof of the lower bound, with one difference. For the lower bound, we use the trivial inequality 

\[\#((\Gamma_\infty \dom \Gamma) \cap \SR_M(Q, \xi;Y)) \leq \#((\Gamma_\infty \dom \Gamma) \cap \SR_M(Q, \xi)).\] For the upper bound in turn, we need to be able to bound from above the number of lattice points with height above $Y/Q$. Written out, we wish to bound the size of the set

\[\{\gamma \in \Gamma_\infty \dom \Gamma \colon \gamma \in \SR_M(Q, \xi), y_{\gamma \bc_j} > Y/Q\}.\] To this end, note that $\gamma \in \SR_M(Q, \xi)$ implies that $t[\gamma g_{\bc_j}]$ lies in an interval of size $\leq 2C_3 q_1^{-1}$ by \cref{item:lemma:derivativecontrol1}. Therefore, at most $1+2C_3q_1^{-1}\ell(\bc_j)^{-1}$ translates of $\gamma$ by elements in $\Gamma_{\bc_j}$ fit in the set 

\[\{\gamma \in \Gamma_\infty \dom \Gamma \colon \gamma \in \SR_M(Q, \xi), y_{\gamma \bc_j} > Y/Q\},\] so 

\begin{align*}&\#\{\gamma \in \Gamma_\infty \dom \Gamma \colon \gamma \in \SR_M(Q, \xi), y_{\gamma \bc_j} > Y/Q\}\\ &\leq \left(1+\frac{2C_3}{q_1 \ell(\bc_j)}\right)\#\{\gamma \in \Gamma_\infty \dom \Gamma /\Gamma_{\bc_j} \colon y_{\gamma \bc_j} > Y/Q\}\\ &\ll_{\xi, \Gamma, \SC} \frac{Q}{Y},\end{align*} where the last inequality follows from \cref{thm:goodpart1}.

To finish, we need to prove equidistribution for $\SR_M(Q, \xi)$ when $M$ is bad (assuming $\SR_M(Q, \xi)$ is non-empty). In this case, $M^{-1}$ is good with respect to $\bc_k$ and $\bc_j$. Therefore $\Gamma_\infty \dom \Gamma$ equidistributes in $\SR_{k, j, M^{-1}}$. We have shown that \[\left|\#\SN_{k, j, M^{-1}}(Q, \xi) - \frac{\Vol \SR_{k, j, M^{-1}}(Q, \xi)}{\Vol G/\Gamma}\right| \ll Q^{\frac{13+2\Theta}{14}+\varepsilon} q_1^{-9/7}.\] Now, right multiplication by $M$ is a simultaneous bijection between $\SN_{j, k, M}(Q, \xi)$ and $\SN_{k, j, M^{-1}}(Q, \xi)$ and the corresponding $\SR$-sets, which proves equidistribution for bad $M$.
\end{proof}

\begin{remark}
    To obtain the generalisation outlined in \cref{rem:intervalgeneralisation}, we can run the same argument but with the sets

    \[\SN_M^I(Q, \xi; Y) = \left\{\gamma \in \SN_M(Q, \xi; Y) \colon x[\gamma g_{\bc_j}], x[\gamma M g_{\bc_k}] \in I\right\}\] and $\ST_M^I(Q, \xi; Y)$ correspondingly, where $I = (i_1, i_2)$. The spacing condition $|x[\gamma g_{\bc_j}]-x[\gamma M g_{\bc_k}]| < \xi/(V_\SC Q)$ implies that the set $\SN_M^I(Q, \xi; Y)$ decomposes into the union of

    \[\SN_1 = \left\{\gamma \in \SN_M(Q, \xi; Y) \colon x[\gamma g_{\bc_j}] \in \left(i_1+\frac{\xi}{V_\SC Q}, i_2 - \frac{\xi}{V_\SC Q}\right)\right\}\] and 

    \[\SN_2 = \left\{\gamma \in \SN_M(Q, \xi; Y) \colon x[\gamma g_{\bc_j}] \in \left(i_1, i_1+\frac{\xi}{V_\SC Q}\right] \cup \left[i_2-\frac{\xi}{V_\SC Q}, i_2\right), x[\gamma M g_{\bc_k}] \in I\right\}.\] To bound the size of the set $\SN_2$, note that \cref{item:lemma:derivativecontrol1} implies that the $t$-coordinate of $\gamma$ lies in a finite interval $J$ (this interval depends on $M$, but its length does not), so we can instead estimate the size of the set

    \[\left\{\gamma \in \Gamma_\infty \dom \Gamma \colon x[\gamma g_{\bc_j}] \in \left(i_1, i_1+\frac{\xi}{V_\SC Q}\right] \cup \left[i_2-\frac{\xi}{V_\SC Q}, i_2\right), 1/Q < y[\gamma g_{\bc_j}] <Y/Q, t[\gamma g_{\bc_j}] \in J\right\},\] which can be done via a dyadic decomposition and \cref{lemma:fixedboxlemma}. For the set $\SN_1$, the same proof as in \cref{prop:equidistributionintro} proves equidistribution of $\SN_1$ in its smoothing. 
\end{remark}

\section{Controlling the error \texorpdfstring{\(\SE_R\)}{ER}}\label{sec:errortermcontrol}

Our goal in this section is to prove \cref{prop:errorcountintro}, that is, to show that the contribution of the pairs $(\gamma, \gamma') \in (\Gamma/\Gamma_{\bc_j}) \times (\Gamma / \Gamma_{\bc_k})$ for which $q(\gamma^{-1}\gamma')$ is greater than some cut-off parameter $R$ is negligible. The main tool we use is \cref{lemma:crossratiotops}, which stated that for $(\gamma, \gamma') \in \SN_{j, k}(Q, \xi)$, we have the bound

\[|q(\gamma \bc_j, \gamma' \bc_k)| \ll_{\xi, \Gamma, \SC} \max\left(\frac{y_{\gamma \bc_j}}{y_{\gamma' \bc_k}}, \frac{y_{\gamma' \bc_k}}{y_{\gamma \bc_j}}\right).\] However, before proving \cref{prop:errorcountintro}, we need to estimate the number of geodesic tops that lie inside a suitably sized box in $\bH$.

\begin{lemma}\label{lemma:fixedboxlemma}
    Let $x \in \bR$ be fixed, and let $\bc$ be a geodesic on $\bH$ whose projection to $\Gamma \dom \bH$ is closed. Then for

    \[\SB = \left\{\gamma \in \Gamma / \Gamma_\bc \colon \frac{1}{Q} < y_{\gamma \bc} < \frac{2}{Q}, |x_{\gamma \bc} - x| < \frac{\xi}{V_{\SC} Q}\right\},\] we have

    \[\#\SB \ll 1,\] where the implied constant depends on $\xi, \Gamma$ and $\bc$. 
 \end{lemma}

\begin{proof}
    Note that for each element in $\SB$, we can choose a coset representative lying in the set

    \[\left\{\gamma \in \Gamma \colon \frac{1}{Q} < y[\gamma g_\bc] < \frac{2}{Q}, |x[\gamma g_\bc] - x| < \frac{\xi}{V_\SC Q}, |t[\gamma g_\bc]| \leq 10 \ell(\bc)\right\},\] where $g_\bc$ is the map taking $\bc_0$ to $\bc$. Changing the variable $\gamma$ to $\eta = \gamma g_{\bc}$, it suffices to bound the number of lattice points in the set

    \[\SB^\ast = \left\{\eta \in \Gamma g_{\bc} \colon \frac{1}{Q} < y[\eta] < \frac{2}{Q}, |x[\eta] - x| < \frac{\xi}{V_\SC Q}, |t[\eta]| \leq 10 \ell(\bc)\right\}.\] We use a packing argument. Choose $\rho = 10\ell(\bc)$ and $\delta < 1/2$ sufficiently small depending on $\Gamma$, so that the symmetric neighbourhood $VV^{-1}$, where $V = V(\delta, \rho)$ intersects $g_\bc^{-1} \Gamma g_\bc$ only at the identity. This means that the translates $\eta V, \eta \in \Gamma g_\bc$ are disjoint, so

    \begin{equation}\# \SB^\ast = \frac{1}{\Vol V} \sum_{\eta \in \SB^\ast} \Vol(\eta V). \label{eq:Bcountfundamentaldomain}\end{equation} Now \cref{lemma:vrightlemma} (this is a thickening lemma for just the right thickening) implies that for all $\eta \in \SB^\ast$ and any $g \in \eta V$, we have

    \[|x[g]-x| \leq \frac{\xi+C\delta}{V_\SC Q}, \quad \quad \frac{1-C\delta}{Q} <y[g] < \frac{2+C\delta}{Q},\] and

    \[|t[g]| \leq 20\ell(\bc)\] where the value of $C$ can vary from inequality to inequality. Therefore, we can bound \cref{eq:Bcountfundamentaldomain} from above by

    \[\# \SB^\ast \leq \frac{1}{\Vol V}\Vol \left\{g \in G^\ast \colon \frac{1-C\delta}{Q} < y[g] < \frac{2+C\delta}{Q}, |x[g]-x| < \frac{\xi + C\delta}{V_\SC Q}, |t[g]| \leq 20\ell(\bc)\right\}.\] To compute the volume of this set, we integrate in the $NAH$ coordinates. This proves the lemma. 
\end{proof}

Using these lemmas, we can prove \cref{prop:errorcountintro}.

\errorprop*

\begin{proof}[Proof of \cref{prop:errorcountintro}]
    By symmetry, it suffices to work with the set 

    \[\SE_R^\ast = \left\{(\gamma, \gamma') \in \SE_R \colon y_{\gamma \bc_j} \geq y_{\gamma' \bc_k} \right\}.\]Now \cref{lemma:crossratiotops} implies that
    \[y_{\gamma \bc_j} \gg_\xi \frac{R}{Q}.\] Replacing the condition $q(\gamma^{-1}\gamma') \geq R$ with $y_{\gamma \bc_j} \gg_{\xi, \Gamma, \SC} R/Q$, we see that 

    \begin{equation}\SE_R^\ast \subset \left\{(\gamma, \gamma') \in \Gamma_\infty \dom [(\Gamma / \Gamma_{\bc_j})\times(\Gamma / \Gamma_{\bc_k})] \colon y_{\gamma \bc_j} \gg_{\xi, \Gamma, \SC} \frac{R}{Q}, y_{\gamma' \bc_k} > \frac{1}{Q}, |x_{\gamma \bc_j} - x_{\gamma' \bc_k}| < \frac{\xi}{V_{\SC} Q}\right\}. \label{eq:biginclusion}\end{equation} To estimate the size of the set on the right-hand side in \cref{eq:biginclusion}, we first sum over $\gamma$ and divide the sum over $\gamma'$ into dyadic ranges of $y_{\gamma' \bc_k}$ to obtain

    \begin{align}\#\SE_R^\ast  &\ll \sum_{\substack{\gamma \in \Gamma/\Gamma_{\bc_j}\\ y_{\gamma \bc_j} \gg R/Q\\ x_{\gamma \bc_j} \in [0, 1)}} \, \, \sum_{\substack{Q^\ast \leq Q\\\text{$Q^\ast$ dyadic}}} \#\left\{\gamma' \in \Gamma / \Gamma_{\bc_k} \colon 1/Q^\ast < y_{\gamma' \bc_k} < 2/Q^\ast, |x_{\gamma \bc_j} - x_{\gamma' \bc_k}| < \frac{\xi}{V_{\SC}Q}\right\}. \label{eq:dyadicboxbound}
    \end{align} The count inside the dyadic sum is bounded by a constant by \cref{lemma:fixedboxlemma}. There are $O(\log Q)$ summands $Q^\ast$, so \cref{eq:dyadicboxbound} is bounded by

    \[\#\SE^\ast_R \ll_{\xi, \Gamma, \SC} \log Q\sum_{\substack{\gamma \in \Gamma / \Gamma_{\bc_j}\\ y_{\gamma \bc_j} \gg R/Q\\ x_{\gamma \bc_j} \in [0, 1)}} 1.\] By \cref{thm:goodpart1}, the inner sum is at most of order $O_{\xi, \Gamma, \SC}(Q/R)$, which proves the proposition. 
\end{proof}

\begingroup
\hypersetup{linkcolor=black}\section{Proof of \texorpdfstring{\cref{thm:maintheorem}}{Theorem 4}}\label{sec:proofofmaintheorem}
\endgroup

We now prove \cref{thm:maintheorem}. The results we need are \cref{prop:equidistributionintro,prop:errorcountintro}, and the estimate \cref{eq:Mcountsimple} on the number of regular classes, which states that 
\[\#\{[M] \in \Gamma_{\bc_j} \dom \Gamma / \Gamma_{\bc_k} \colon \text{$M$ regular}, \, \,|q(\bc_j, M\bc_k)| \leq R\} \ll_{\Gamma, \SC} R.\]

\maintheorem*

\begin{proof}[Proof of \cref{thm:maintheorem}]
    Fix a parameter $R > 0$ satisfying the hypothesis of \cref{prop:errorcountintro}, whose value we will determine later. Moving from the tuple $\gamma, \gamma'$ to the relative pair $\gamma, [M]$ as in \cref{sec:reduction} (see \cref{eq:unsmoothecountoversum}), we obtain
    \begin{align*}\#\SN_{j, k}(Q, \xi) = \sum_{\substack{[M] \in \Gamma_{\bc_j} \dom\Gamma/ \Gamma_{\bc_k}\\ \text{$[M]$ regular}}} \#\SN_M(Q, \xi),\end{align*} where $\SN_M(Q, \xi)$ is as in \cref{eq:unsmoothedMcount}. We truncate the sum over $[M]$, discard the terms for which $|q(M)| \geq R$ by \cref{prop:errorcountintro} and replace the discrete counts by volumes by \cref{prop:equidistributionintro} to obtain

    \begin{equation}\#\SN_{j, k}(Q, \xi) = \sum_{\substack{[M] \in \Gamma_{\bc_j} \dom \Gamma/\Gamma_{\bc_k}\\ \text{$M$ regular}\\ |q(M)| < R}} \left(\frac{\Vol \SR_M(Q, \xi)}{\Vol G/\Gamma} + O_{\Gamma, \SC, \xi}\left( Q^{\frac{13+2\Theta}{14}} q_1^{-9/7}\right)\right) + O_{\Gamma, \SC, \xi}\left(\frac{Q \log Q}{R}\right). \label{eq:paircorrelationcountfirsterrors}\end{equation} Estimating the error term inside the sum \cref{eq:paircorrelationcountfirsterrors} using \cref{eq:Mcountsimple}, we find that  

    \[\sum_{\substack{[M] \in \Gamma_{\bc_j} \dom \Gamma /\Gamma_{\bc_k}\\\text{$M$ regular}\\ |q(M)| < R}} Q^{\frac{13+2\Theta}{14}} q_1^{-9/7} \ll Q^{\frac{13+2\Theta}{14}}.\] Substituting this into \cref{eq:paircorrelationcountfirsterrors} yields

    \begin{equation}\#\SN_{j, k}(Q, \xi) = \sum_{\substack{[M] \in \Gamma_{\bc_j} \dom \Gamma/\Gamma_{\bc_k}\\\text{$M$ regular}\\ |q(M)| < R}} \frac{\Vol \SR_M(Q, \xi)}{\Vol G/\Gamma} + O_{\Gamma, \SC, \xi}\left(Q^{\frac{13+2\Theta}{14}} +\frac{Q \log Q}{R}\right). \label{eq:paircorrelationcountseconderrors}\end{equation} Writing the volume of $\SR_M(Q, \xi)$ in terms of $f_M$ and extending the summation to all $M$ incurs an error of at most

    \[\frac{Q}{\Vol G/\Gamma}\sum_{\substack{[M] \in \Gamma_{\bc_j} \dom \Gamma/\Gamma_{\bc_k}\\ \text{$M$ regular}\\ |q(M)| \geq R}} \int_0^\zeta f_M(z) \frac{\dee z}{z^2}\ll_{\Gamma, \xi, \SC}\ \frac{Q}{R}\] thanks to \cref{item:lemma:volumeboundf_Mpart1}. Substituting this into \cref{eq:paircorrelationcountseconderrors} yields

    \begin{equation}\#\SN_{j, k}(Q, \xi) = \frac{Q}{\Vol G/\Gamma}\sum_{\substack{[M] \in \Gamma_{\bc_j} \dom \Gamma/\Gamma_{\bc_k}\\ \text{$M$ regular}}} \int_0^\zeta f_M(z) \frac{\dee z}{z^2} + O_{\Gamma, \SC, \xi}\left(Q^{\frac{13+2\Theta}{14}} + \frac{Q \log Q}{R}\right).\label{eq:paircorrelationcountthirderrors}\end{equation} Finally, choosing $R = Q^{(1-2\Theta)/14}$, we obtain 

    \[\#\SN_{j, k}(Q, \xi) = \frac{Q}{\Vol G/\Gamma} \sum_{\substack{[M] \in \Gamma_{\bc_j} \dom \Gamma /\Gamma_{\bc_k}\\ \text{$M$ regular}}} \int_0^\zeta f_M(z) \frac{\dee z}{z^2} + O_{\Gamma, \SC, \xi, \varepsilon}\left(Q^{\frac{13+2\Theta}{14} + \varepsilon}\right)\] for any $\varepsilon > 0$. Summing over all pairs of $\bc_j, \bc_k$ in $\SC$, we arrive at the theorem. 
\end{proof}

To pass from \cref{thm:maintheorem} to \cref{thm:maintheoremcongruences} we use the correspondence of Marklof and Welsh \cite[Section 5]{marklofwelsh}, which we will explain in the next section. 

\section{Relating quadratic congruences and double coset decompositions}\label{sec:quadraticcongruences}

We outline the correspondence between the double coset decomposition given in \cref{lemma:doublecosetdecompositionlemma} and solutions of quadratic congruences. We are especially interested in how to interpret the $t$-coordinate given by the $NAH$ decomposition in an arithmetic setting. We will also give a sketch of the proof of \cref{thm:maintheoremjoint}, and explain how to move from tops to congruences to obtain our results. Let us start by stating the correspondence theorem of Marklof and Welsh, specialised to the case $\Gamma = \SL_2(\bZ)$ and $D \not \equiv 1 \bmod 4$.

\begin{theorem}[{\cite[Theorem 5.1]{marklofwelsh}}]\label{thm:quadraticcongruencebij} Let $D > 0$ be square-free and $D \not\equiv 1 \bmod 4$. Then there exists a set of geodesics $\{\bc_1, \ldots, \bc_h\}$ which project to closed geodesics of equal length on $\SL_2(\bZ) \dom \bH$ with the following properties:
\begin{enumerate}[label=(\roman*), ref=\thelemma(\roman*)]
    \item For any positive integer $m$ and $\mu \in \bZ/m\bZ$ such that $\mu^2 \equiv D \bmod m$, there is a unique $k \in \{1, \ldots, h\}$ and double coset $\Gamma_\infty \gamma \Gamma_{\bc_k} \in \Gamma_\infty \dom \SL_2(\bZ) / \Gamma_{\bc_k}$ such that

    \begin{equation}z_{\gamma \bc_k} \equiv -\frac{\mu}{m} + i\frac{\sqrt{D}}{m} \bmod \Gamma_\infty. \label{eq:topcondition}\end{equation}
    \item Conversely, given a $k \in \{1, \ldots, h\}$ and double coset $\Gamma_\infty \gamma \Gamma_{\bc_k} \in \Gamma_\infty \dom \SL_2(\bZ) / \Gamma_{\bc_k}$ with $\gamma \bc_k$ positively oriented, there exists a unique positive integer $m$ and $\mu \in \bZ/m \bZ$ satisfying $\mu^2 \equiv D \bmod m$ such that \cref{eq:topcondition} holds.
\end{enumerate}    
\end{theorem}

\begin{remark}
    Marklof and Welsh work with the choice $\Gamma = \Gamma_0(n)$, which allows them to pick out solutions modulo $m$ where $m$ is divisible by $n$ (see \cref{rem:latticechoicedivisibility,rem:latticechoice}). This requires additional care, mainly to understand the action of $\Gamma_0(n)$ on binary quadratic forms of discriminant $4D$. There is also a further generalisation to the case where $D \equiv 1 \bmod 4$ due to Li and Welsh \cite{liwelsh}, where the difficulty comes from the fact that the order $\bZ[\sqrt{D}]$ is not maximal. Neither of these generalisations changes the explicit correspondence between the solutions to quadratic congruences and geodesic tops, and so we will assume that $\Gamma = \PSL_2(\bZ)$ and $D \not\equiv 1 \bmod 4$ for simplicity.
\end{remark}

We will work with $\SL_2(\bZ)$ in this section instead of $\PSL_2(\bZ)$, as we work explicitly with certain matrices. The idea behind the correspondence is to encode the solution of the quadratic congruence as an ideal, and interpret this ideal as a lattice in $\bR^2$ with respect to two different bases. The change of basis matrix $\gamma$ corresponds to this solution of the quadratic congruence.

To start, to a solution \[\mu^2 \equiv D \bmod m,\] we associate the primitive ideal $\km = (\sqrt{D}-\mu, m)$. We embed $\bZ[\sqrt{D}]$ into $\bR^2$ via the map $\sigma_1$, given by \begin{equation}a+b\sqrt{D} \mapsto (b\sqrt{D}, a).\label{eq:ringembedding}\end{equation} We will write bases of lattices as matrices with rows corresponding to their basis vectors, so that (orientation-preserving) changes of basis correspond to left multiplication by elements in $\SL_2(\bZ)$. With this convention, a basis for the lattice corresponding to $\km$ is given by 

\[B_\km = \begin{pmatrix}
    \sqrt{D} & -\mu\\ 0 & m
\end{pmatrix}.\] In particular, we note that 

\begin{equation}n(r) B_\km = \begin{pmatrix}
     1 & r\\ 0 & 1
\end{pmatrix} \begin{pmatrix}
    \sqrt{D} & -\mu\\ 0 & m
\end{pmatrix} = \begin{pmatrix}
    \sqrt{D} & -\mu+rm\\ 0 & m
\end{pmatrix}. \label{eq:uppertriangularaction}\end{equation} Thus, as $\mu$ is determined modulo $m$, the basis matrix $B_\km$ is only determined up to multiplication on the left by $n(r)$, where $r \in \bZ$.

We want to compare the basis $B_\km$ to another natural basis of the lattice corresponding to $\km$. To construct this alternative basis, fix a set of representatives $\kn_1, \ldots, \kn_h$ of the narrow ideal classes of $\bQ(\sqrt{D})$, so $h$ is the narrow class number of $\bQ(\sqrt{D})$. Let $k \in \{1, \ldots, h\}$ be the index such that $\km$ and $\kn_k$ lie in the same narrow ideal class. By definition, there exists a totally positive $\xi = \alpha + \beta\sqrt{D} \in \bQ(\sqrt{D})$ such that $\xi \kn_k = \km$. The choice of $\xi$ is unique up to multiplication by a totally positive unit. Let $B_k$ be the positively oriented basis matrix of $\kn_k$ embedded into $\bR^2$ as a lattice via the map $\sigma_1$, and write $\eta_1, \eta_2$ for the basis vectors of the lattice corresponding to $\kn_k$, i.e. for the rows of $B_k$. Now $\xi \eta_1, \xi \eta_2$ form a basis for the lattice corresponding to $\km$. The corresponding basis matrix is equal to 

\[B_k\begin{pmatrix}
    \alpha & \beta\sqrt{D}\\ \beta\sqrt{D} & \alpha
\end{pmatrix}.\] As the rows of the above matrix and $B_\km$ span the same lattice in $\bR^2$, there must exist a $\gamma \in \SL_2(\bZ)$ such that

\begin{equation}\gamma B_k \begin{pmatrix}
    \alpha & \beta\sqrt{D}\\ \beta\sqrt{D} & \alpha
\end{pmatrix} = \begin{pmatrix}
    \sqrt{D} & -\mu\\ 0 & m
\end{pmatrix}. \label{eq:equalityoflattices}\end{equation} 

Note that changing the representative of $\mu \bmod m$ changes $\gamma$ by left multiplication by an element of $\Gamma_\infty$, as we noted in \cref{eq:uppertriangularaction}. Changing $\xi$ by a totally positive unit changes $\gamma$ by right multiplication by an element of $\Gamma_k$, given by

\begin{equation}\Gamma_k = \Gamma \cap \left\{\pm B_k \begin{pmatrix}
    \varepsilon^{(1)} & \varepsilon^{(2)}\sqrt{D}\\ \varepsilon^{(2)}\sqrt{D} & \varepsilon^{(1)}
\end{pmatrix} B_k^{-1}\colon \text{$\varepsilon = \varepsilon^{(1)}+ \varepsilon^{(2)}\sqrt{D}$ a totally positive unit}\right\}.\label{eq:prestabiliser}\end{equation} Therefore, the double coset $\Gamma_\infty \gamma \Gamma_k$ is independent of these choices.

Looking more carefully at the decomposition of $\gamma$ given by \cref{eq:equalityoflattices}, we can rearrange it as 

\begin{equation}\gamma B_k = m^{1/2}D^{1/4}N(\xi)^{-1}\begin{pmatrix}
    1 & -\mu/m\\ 0 & 1\\
\end{pmatrix} \begin{pmatrix} \frac{D^{1/4}}{m^{1/2}} & 0 \\ 0 & \frac{m^{1/2}}{D^{1/4}}\end{pmatrix}\begin{pmatrix}
    \alpha & -\beta\sqrt{D}\\ -\beta\sqrt{D} & \alpha
\end{pmatrix}. \label{eq:almostfullarithmeticdecomp}\end{equation} As $N(\xi) N(\kn_k) = N(\km), N(\km) = m$ and $\det B_k = \sqrt{D}N(\kn_k)$, we can write \cref{eq:almostfullarithmeticdecomp} as 
\[\gamma (\det B_k)^{-1/2}B_k = n(-\mu/m)a\left(\sqrt{D}/m\right)h(\theta)\] in the notation of \cref{eq:subgroupdefns}, where 

\[\theta =  \log \frac{\sigma(\xi)}{\xi},\] and $\sigma$ is the non-trivial field automorphism of $\bQ(\sqrt{D})$. Therefore, after fixing the ideal representatives $\kn_1, \ldots, \kn_h$, we obtain the following explicit correspondence between the data $(\mu, m, \xi, \kn_k)$ and a double coset in $\Gamma_\infty \dom \SL_2(\bZ) / \Gamma_{k}$ given by \begin{equation}(\mu, m, \xi, \kn_k) \mapsto n(-\mu/m)a\left(\sqrt{D}/m\right)h(\theta) g_k^{-1}, \label{eq:correspondenceexplicit}\end{equation} where $g_k = (\det B_k)^{-1/2} B_k$. \cref{lemma:doublecosetdecompositionlemma} gives the geometric interpretation of these $NAH$ coordinates. Furthermore, the angle $\theta$ determines the point on $\bc_0$, the unit semicircle, which is mapped to the top of $\gamma B_k \bc_0$. In this case, that point is $h(-\theta) i$.

The correspondence \cref{eq:correspondenceexplicit} lets us infer \cref{thm:maintheoremcongruences} from \cref{thm:maintheorem}, up to verifying that \begin{equation}V_\SC = \frac{\ell(\SC)}{2\pi \Vol(\Gamma \dom \bH)} = \sqrt{D} L(1, \chi_{4D}) \zeta(2)^{-1}\label{eq:VSCarithmetic}\end{equation} in the arithmetic setting. Note first that the totally positive units of $\bZ[\sqrt{D}]$ are generated by a single element $\varepsilon_+$, which we can choose to be greater than $1$. With this choice of $\varepsilon_+$, we have 

\[\Gamma_k = \Gamma_{B_k \bc_0} = \left\{\pm B_k h(n \ell) B_k^{-1} \colon n \in \bZ\right\}\] where $h(t)$ is as in \cref{eq:subgroupdefns}, $\Gamma_{B_k \bc_0}$ is the stabiliser of the geodesic $B_k \bc_0$ in $\SL_2(\bZ)$, and $\ell = 2\log \varepsilon_+$. The length of the geodesic $g_k \bc_0$ is then $2 \log \varepsilon_+$. The collection of geodesics $\SC$ in this case is given by 

\[\SC = \{g_1 \bc_0, \ldots, g_h \bc_0\}.\] Each of them has the same length, so $\ell(\SC) = 2h \log \varepsilon_+$, where $h$ is the narrow class number of $\bQ(\sqrt{D})$. By the narrow class number formula, we have \[h \log \varepsilon_+ = 2 \sqrt{D} L(1, \chi_{4D}) \quad \text{so} \quad \ell(\SC) = 4\sqrt{D} L(1, \chi_{4D}).\] Using the fact that $\Vol(\Gamma \dom \bH) = \pi/3$, we find that \[V_\SC = \sqrt{D}L(1, \chi_{4D})\zeta(2)^{-1}.\] Finally, to obtain the exact form of the theorem as in \cref{thm:maintheoremcongruences}, note that counting solutions to congruences with modulus $< Q$ corresponds to counting tops with height $> \sqrt{D}/Q$, so changing the variable $Q \mapsto Q/\sqrt{D}$ leads to \cref{thm:maintheoremcongruences}.

We will not present the correspondence between tops and quadratic congruences in the case where $D \equiv 1 \bmod 4$, which is due to Li and Welsh \cite{liwelsh}. This case requires substantially more work, as the order $\bZ[\sqrt{D}]$ is not maximal in the ring of integers of $\bQ(\sqrt{D})$. However, we will mention that the constants $C_D$ are also characterised by the asymptotic relation

\[\sum_{m \leq Q} |Q_D(m)| \sim C_D Q,\] where $Q_D$ is defined as in the introduction. The Dirichlet series 

\[F_D(s) = \sum_{m \geq 1} \frac{|Q_D(m)|}{m^s}\] factors into an Euler product. This Euler product agrees with the Euler product of \[\frac{\zeta(s)L(s, \chi_{D})}{\zeta(2s)},\] when $D \equiv 1 \bmod 4$ at every odd prime. Separately computing the contribution at the prime $2$ for $D \equiv 1, 5 \bmod 8$, we arrive at the constants given in \cref{thm:maintheoremcongruences}.

To prove \cref{thm:maintheoremjoint}, it suffices to show that for any geodesic $\bc$ projecting to a closed geodesic in $\Gamma \backslash \bH$, the sequence

\[(x[\gamma g_\bc], t[\gamma g_\bc]/\ell(\bc))_{\gamma \in \Gamma_\infty \dom \Gamma/\Gamma_{\bc}}\] ordered by $1/y[\gamma g_\bc]$ equidistributes jointly on $\bS^{1} \times \bS^{1}$. In other words, to show \cref{thm:maintheoremjoint}, we need to show that for fixed subintervals $I, J$ of $\bR/\bZ$, the size of the set \begin{equation}\SP(Q, I, J) = \left\{\gamma \in \Gamma_\infty \dom \Gamma / \Gamma_{\bc} \colon y[\gamma g_\bc] > 1/Q, x[\gamma g_\bc] \bmod 1 \in I, t[\gamma g_\bc]/\ell(\bc) \bmod 1 \in J\right\}\label{eq:testsetequidistribution}\end{equation} can be estimated as \begin{equation}\#\SP(Q, I, J) = C|I||J|Q + O\left(Q^{(9+2\Theta)/10+\varepsilon}\right)\label{eq:testsetasymptotic}\end{equation} for a constant $C$. The proof uses the same smoothing strategy as in \cref{prop:equidistributionintro}. The proof is much simpler, as the counting region $P(Q, I, J)$ is drastically easier to describe than the regions $\SR_M(Q, \xi)$. As in the proof of \cref{prop:equidistributionintro}, the starting point for this is a thickening lemma (cf. \cref{lemma:mainthickening}). 

\begin{lemma}\label{lemma:mainthickeningjoint}
    For an interval $K \subset (0, 1)$, we write $K_\delta$ for the Minkowski sum \[K + (-\delta, \delta) = \left\{k+\varepsilon \colon k \in K, \varepsilon \in (-\delta, \delta)\right\}.\] Fix subintervals $I, J$ of $(0, 1)$, a sufficiently small $\delta > 0$, and assume $Y^2 \ll Q$. Furthermore, pick the thickening neighbourhoods $U = U(\delta)$ and $V = V(\delta, 10\ell(\bc))$. Define the set $\SSL(Q, I, J; Y)$ as 

    \[\SSL(Q, I, J; Y) = \left\{g \in G^\ast \colon \frac{1}{Q} < y[g] < \frac{Y}{Q}, x[g] \in I, t[g]/\ell(\bc) \in J\right\}.\] Then there exists a constant $C_5 = C_5(\bc)$ such that for $\delta_1 = 1+C_5 \delta$ and $\delta_2 = C_5 \delta$, we have the inclusions

    \[\SSL(Q, I, J; Y)^+ \subset \SSL(\delta_1Q, I_{\delta_2}, J_{\delta_2}; 2Y)\] and

    \[\SSL(Q, I, J; Y) \subset \SSL(\delta_1 Q, I_{\delta_2}, J_{\delta_2}; 2Y)^-,\] where the notation $\SSL^\pm$ is as in \cref{lemma:mainthickening} (see \cref{eq:thickeningdefn,eq:thinningdefn}).
\end{lemma}

Using this thickening lemma, we can repeat the averaging argument used to prove \cref{prop:equidistributionintro} to obtain the desired equidistribution statement. Here, we pass from $\SSL$ to $\SP$ using two bump functions $\nu_1, \nu_2$, like the $\nu$ we used to prove \cref{prop:equidistributionintro}, with $\nu_1$ periodising the $x$-coordinate and $\nu_2$ periodising the $t$-coordinate. We can make a slight optimisation and choose $\varepsilon = \delta$ for the right neighbourhood $V(\varepsilon, \rho)$. Proceeding with this smoothing argument, we obtain

\[\#\SP(Q, I, J) = \frac{\ell(\bc)}{\Vol G/\Gamma} |I||J| Q + O_\varepsilon\left(\delta Q + \frac{Q}{Y}+\delta^{-4+\varepsilon}Q^{1/2+\Theta}\right).\] The three error terms arise, respectively, from relating the volume of the thickened (or thinned) set $\SSL^\pm$ (with appropriate parameters) to the volume of the set $\SSL(Q, I, J; Y)$, removing the height cut-off $y \leq Y/Q$, and the effective decay of matrix coefficients. These error terms arise in exactly the same way as in the proof of \cref{prop:equidistributionintro}. Balancing the parameters $Y$ and $\delta$, we obtain the desired equidistribution theorem for the $x-$ and $t-$coordinates.

\begin{theorem}
    Let $\Gamma$ be a lattice of $\PSL_2(\bR)$ with a cusp of width one at infinity, and let $\bc$ be a geodesic which is closed and of length $\ell(\bc)$ on $\Gamma \dom \bH$. Furthermore, let $I, J$ be subintervals of $[0, 1)$ and $\SP(Q, I, J)$ as in \cref{eq:testsetequidistribution}. Then

    \[\# \SP(Q, I, J) = \frac{\ell(\bc)}{\Vol G/\Gamma}|I||J|Q + O_{\Gamma, \bc,\varepsilon}(Q^{(9+2\Theta)/10 + \varepsilon}),\] where $\Theta$ is a spectral gap for $\Gamma$.
\end{theorem}

Using \cref{eq:correspondenceexplicit} to pass from the double coset decomposition to the data $(\mu, m, \xi)$ (after choosing the geodesic $\bc$ to correspond to the ideal $\kn$), we obtain \cref{thm:maintheoremjoint}.

\appendix

\crefalias{section}{appendix}

\begingroup
\hypersetup{linkcolor=black}\section{Proofs of \texorpdfstring{\cref{lemma:ugvlemma,lemma:fullinversion}}{Lemmas 12 and 14}}\label{sec:appendixA}
\endgroup

\cref{lemma:uleftlemma,lemma:vrightlemma} provide estimates for left and right multiplication by elements of $U(\delta)$ and $V(\varepsilon, \rho)$ respectively. Applying these estimates separately to $ugv$, we obtain \cref{lemma:ugvlemma}. We will use the notation $x[g], y[g], t[g]$ as in \cref{sec:background}.

\begin{lemma}\label{lemma:uleftlemma}
    Let $g \in G^\ast$, and $u = n(\omega)a(s+1)h(\tau) \in U(\delta)$ where $\delta \leq C_6/A < 1/2$ for $C_6$ an absolute constant and $A = x[g]^2+y[g]^2+1$. Then we have the estimates

    \begin{equation*}|y[ug]-y[g]|\leq 4y[g](|x[g] \tau| + A \tau^2 + |s|), \quad |x[ug] - x[g]| \leq |\omega| + 4(s+1)A|\tau| + |s||x[g]|\end{equation*} and \[|t[ug] - t[g]| \leq 8 y[g]|\tau|.\]
\end{lemma}

\begin{proof}
    Thanks to the identity $z_{n(x)a(y)\bc}=n(x)a(y)z_{\bc}$, most of the work comes from estimating the coordinates of $h(\tau)g$. Writing $g = n(x)a(y)h(t)$, we compute

    \[h(\tau)n(x)a(y) = \begin{pmatrix}
        y^{1/2}\cosh(\tau/2) & xy^{-1/2} \cosh(\tau/2) + y^{-1/2}\sinh(\tau/2)\\
        y^{1/2}\sinh(\tau/2) &  xy^{-1/2} \sinh(\tau/2) + y^{-1/2}\cosh(\tau/2)
    \end{pmatrix}.\] First of all, we need to verify that $h(\tau)n(x)a(y)$ lies in $G^\ast$, to which end we need to show that

    \[(xy^{-1/2} \sinh(\tau/2) + y^{-1/2} \cosh(\tau/2))^2 - y \sinh^2 \tau/2 = \frac{\cosh^2 \tau/2}{y}\left((1+x\tanh\tau/2)^2 - y^2\tanh^2 \tau/2\right)\] is positive for all $\tau$ sufficiently small. Noting that $|\tanh \tau| \leq 2 |\tau|$, and using the assumption $|\tau| \leq C_6 A^{-1}$ we estimate

    \[|1-((1+x\tanh(\tau/2))^2 - y^2 \tanh^2 \tau/2)| \leq |2x\tanh(\tau/2)| + |(x^2-y^2)\tanh^2 \tau/2| \leq \frac{1}{2}.\] This implies that

    \[(xy^{-1/2} \sinh(\tau/2) + y^{-1/2} \cosh(\tau/2))^2 - y \sinh^2 \tau/2 > 0,\] and so $ug \in G^\ast$. Write $D_\tau$ for 

    \[(1+x\tanh\tau/2)^2 - y^2\tanh^2 \tau/2,\] and $x^\ast, y^\ast, t^\ast$ for the $N, A, H$-coordinates of $h(\tau)g$, so 

    \[y^\ast = \frac{y(1-\tanh^2\tau/2)}{D_\tau}.\] For the other coordinates, we compute that

    \[x^\ast = \frac{x + (x^2+1-y^2)\tanh(\tau/2) + x \tanh^2(\tau/2)}{D_\tau}, \quad t^\ast = t + 2\arctanh\left(\frac{y \tanh(\tau/2)}{1 + x\tanh(\tau/2)}\right).\] Now using the fact that $D_\tau \geq 1/2$, we find that

    \[\left|\frac{y^\ast}{y}-1\right| \leq \left|\frac{1-\tanh^2\tau/2-D_\tau}{D_\tau}\right| \leq \left|\frac{-2x\tanh(\tau/2)-(1+x^2-y^2)\tanh^2(\tau/2)}{D_\tau}\right| \leq 4|x| |\tau| + 4A \tau^2,\] and similarly

    \begin{align*}|x^\ast - x| &= \left| \frac{(1-x^2-y^2)\tanh(\tau/2) + x(1-x^2+y^2)\tanh^2(\tau/2)}{D_\tau} \right|\\
    &\leq 2\left|(1-x^2-y^2)\tanh(\tau/2) + x(1-x^2+y^2)\tanh^2(\tau/2)\right|\\
    &\leq 2A |\tau| + 2|x|A |\tau|^2\\
    &\leq 4 A |\tau|.
    \end{align*}

    For the $t$-coordinate, we have 

    \begin{equation}|t^\ast - t| = 2\left|\arctanh\left(\frac{y \tanh(\tau/2)}{1+x\tanh(\tau/2)}\right)\right|. \label{eq:leftthickendtdifference}\end{equation} As $\delta < 1/2$, we have $|x\tanh \tau| \leq 1/2$, which implies that 

    \[\left|\frac{y\tanh(\tau/2)}{1+x \tanh(\tau/2)}\right| \leq 2|y| |\tanh(\tau/2)|.\] Taylor expanding \cref{eq:leftthickendtdifference} in $\tau$, we find that

    \[|t^\ast -t| \leq 8|y| |\tau|.\] Finally, using the commutation relation $a(y)n(x) = n(xy)a(y)$, we have

    \[n(\omega)a(s+1)n(x^\ast)a(y^\ast)h(t^\ast) = n(\omega+(s+1)x^\ast)a(y^\ast(s+1))h(t^\ast),\] from which the lemma follows.
\end{proof}

\begin{lemma}\label{lemma:vrightlemma}
    Let 

    \[v = n_-(a)h(r)n_+(b) \in V(\delta, \rho),\] and assume that $\delta < 1/16$. If, in addition, $g \in G^\ast$ satisfies $|t[g]| \leq \rho$, we have

    \[\left|\frac{y[gv]}{y[g]}-1\right| \leq 4(|\alpha|+|\beta|), \quad |x[gv] - x[g]| \leq 4y[g](|\alpha|+|\beta|)\] and \[|t[gv]-t[g]-r| \leq 4(|\alpha|+|\beta|),\] where 

    \[\alpha = e^{-t[g]} a, \quad \beta = e^{(t[g]+r)} b.\]
\end{lemma}

\begin{proof}
    Recall the commutation relations

    \begin{equation}h(t)n_-(a) h(-t) = n_-(e^{-t}a), \quad h(t) n_+(b) h(-t) = n_+(e^{t} b). \label{eq:commutationrelation}\end{equation}  Let us write $g = n(x)a(y)h(t)$ for brevity. By the commutation relations \cref{eq:commutationrelation}, we have \[n(x)a(y)h(t)v = n(x)a(y)n_-(\alpha)n_+(\beta)h(t+r),\] where

\[\alpha = e^{-t} a, \quad \beta = e^{t+r} b.\] This implies that the top of $gv \bc_0$ is given by $n(x)a(y)z_{w\bc_0},$ where $w = n_-(\alpha)n_+(\beta)$. We compute the top of $w \bc_0$ by seeing where $w$ takes the endpoints of $\bc_0$. As $n_-$ fixes $-1$ and $n_+$ fixes 1,
\[w(1) = n_-(\alpha)(1) = \frac{1+2\alpha}{1-2\alpha}.\] Therefore \[|w(1)-1| \leq 8|\alpha|\] when $|\alpha| \leq 1/4$. For $w(-1)$ we compute that

\[w(-1) + 1 = \frac{-4\beta}{1-2\beta+4\alpha\beta},\] which we estimate by the fact that 

\[|1-2\beta + 4\alpha\beta| \geq \frac{1}{2}\] for $|\alpha|, |\beta| \leq 1/8,$ and so 

\[|w(-1)+1| \leq 8|\beta|.\] The top of $w\bc_0$ is therefore at

\[\frac{w(1)+w(-1)}{2} + i \frac{w(1)-w(-1)}{2},\] and so we deduce that 

\[|x[gv] - x[g]| \leq \frac{y[g]}{2}|w(1)+w(-1)| \leq 4y[g](|\alpha| + |\beta|), \quad \left|\frac{y[gv]}{y[g]}-1\right| \leq 4(|\alpha|+|\beta|).\] Finally, to estimate the difference in the $t$-coordinate, we recall that multiplying on the left by $n(\cdot)a(\cdot)$ does not affect the $t$-coordinate, so 

\begin{equation}t[gv] = t[g]+r+2\arctanh\frac{w_{21}}{w_{22}}, \label{eq:tcoordinaterightthickening}\end{equation} where $w_{21}, w_{22}$ are the lower row entries of $w$. Multiplying out, we find that

\[w_{21} = \beta-\alpha-2\alpha\beta, \quad w_{22} = 2\alpha\beta-\alpha-\beta+1,\] so \[2 \arctanh \frac{w_{21}}{w_{22}} = \log(1-2\alpha) - \log(1-2\beta+4\alpha\beta).\] By the mean value theorem, we can estimate the first logarithm by

\[|\log(1-2\alpha)| \leq \frac{1}{1-2 \cdot (1/8)} |2\alpha| \leq \frac{8}{3}|\alpha|,\] and an identical argument shows that \[|\log(1-2\beta+4\alpha\beta)| \leq \frac{40}{11}|\beta|.\] Substituting these bounds into \cref{eq:tcoordinaterightthickening}, we obtain

\[|t[gv]-t[g]-r| \leq \frac{8}{3}|\alpha| + \frac{40}{11}|\beta| \leq 4(|\alpha|+|\beta|).\]
\end{proof}

Finally, we will give a proof of \cref{lemma:fullinversion}. 

\fullinversion*

\begin{proof}
    \begin{enumerate}[label=(\roman*)]
        \item Write $u \in U(\delta)$ as $n(\omega) a(1+\eta) h(\tau)$, so 

    \[u^{-1} = h(-\tau) a((1+\eta)^{-1}) n(-\omega) = \frac{1}{\sqrt{1+\eta}}\begin{pmatrix}
        \cosh(\tau/2) & - \omega \cosh(\tau/2) - (1+\eta) \sinh(\tau/2)\\ -\sinh(\tau/2) & \omega \sinh(\tau/2) + (1+\eta) \cosh(\tau/2)
    \end{pmatrix}.\] Let us write $A, B, C, D$ for the entries of $u^{-1}$. We need to first show that $u^{-1}$ has an $NAH$ decomposition, to which end we can compute that

    \begin{align}D^2-C^2 &= \left(\omega \frac{\sinh(\tau/2)}{\sqrt{1+\eta}} + \sqrt{1+\eta} \cosh(\tau/2)\right)^2 - \left(\frac{\sinh(\tau/2)}{\sqrt{1+\eta}}\right)^2 \notag\\ &= 1+\eta + \left(1+\eta +\frac{\omega^2-1}{1+\eta}\right)\sinh^2(\tau/2) + 2\omega \sinh(\tau/2)\cosh(\tau/2), \label{eq:denominatorcomputation}\end{align} which we see to be positive for sufficiently small $\delta$.

    As we have shown that $u^{-1}$ has the desired decomposition, let us write 

    \[u^{-1} = n(x^\ast) a(1+\eta^\ast) h(t^\ast)\] and again $A, B, C, D$ for the entries of $u^{-1}$. By assumption $\delta < 1/300$. We start by considering the denominator $D^2 - C^2$. By \cref{eq:denominatorcomputation}, we have

    \begin{equation}D^2 - C^2 = 1+ \eta +\left(1+\eta + \frac{\omega^2-1}{1+\eta}\right) \sinh^2(\tau/2) + 2\omega \sinh(\tau/2) \cosh(\tau/2). \label{eq:D2C2denominator}\end{equation} For $\delta < 1/300$, we have the explicit inequalities $|\sinh(\tau/2)| \leq 2\delta$ and $\cosh(\tau/2) \leq 2$. Also, we can estimate

    \[\left|1+\eta +\frac{\omega^2-1}{1+\eta}\right| \leq 3\delta,\] so \cref{eq:D2C2denominator} can be bounded by

    \begin{equation}|D^2-C^2-1| \leq \delta+12\delta^3+8\delta^2 \leq 2\delta. \label{eq:denominatorbound}\end{equation} Therefore, $|\eta^\ast| \leq 3\delta$.
    
    To estimate $x^\ast$, we compute that

    \[BD-AC = -\omega(\cosh^2(\tau/2) + \sinh^2(\tau/2)) - \sinh(\tau/2) \cosh(\tau/2) \left(\frac{2\eta + \eta^2+\omega^2}{1+\eta}\right).\] Using the same bounds on $\sinh(\tau/2)$ and $\cosh(\tau/2)$ we used for estimating $\eta^\ast$, we find that \[|BD-AC| \leq 2\delta+12\delta^2.\] Using \cref{eq:denominatorbound}, we can estimate $x^\ast$ as

    \[|x^\ast| \leq \frac{2\delta+12\delta^2}{1-2\delta} < 3\delta.\]

    Finally, for $t^\ast$, we first compute that

    \[\tanh(t^\ast/2) = \frac{C}{D} = -\frac{\tanh(\tau/2)}{1+\eta + \omega \tanh(\tau/2)}.\] We have the explicit bounds $|\tanh(\tau/2)| \leq |\tau|/2 \leq \delta/2$. Therefore, 

    \[|\tanh t^\ast/2| \leq \frac{\delta/2}{1-\delta-\delta^2} \leq \delta.\] Using the integral representation of $\arctanh$, we find that

    \[|t^\ast| \leq 2\int_0^{\delta} \frac{1}{1-u^2} \intdee u \leq \frac{2\delta}{1-2\delta} < 3\delta,\] which proves the lemma. 
    \item We compute that

    \[(n_-(a)h(r)n_+(b))^{-1} = n_+(-b)h(-r)n_-(-a).\] Using the commutation relations \cref{eq:commutationrelation}, we find that 

    \begin{equation}(n_-(a)h(r)n_+(b))^{-1} = h(-r)n_+(-e^{r}b)n_-(-a). \label{eq:inversecommutated}\end{equation} We also compute that

    \[n_+(b)n_-(a) = n_-\left(\frac{a}{1+4ab}\right) h(2\log(1+4ab)) n_+\left(\frac{b}{1+4ab}\right),\] which we substitute into \cref{eq:inversecommutated} to obtain

    \begin{equation}
        (n_-(a)h(r)n_+(b))^{-1} = n_-\left(-\frac{e^{r}a}{1+4e^{r}ab}\right)h(-r+2\log(1+4e^{r}ab))n_+\left(-\frac{e^{r}b}{1+4e^{r}ab}\right) \label{eq:inversewellcommutated}.
    \end{equation} As $e^\varepsilon \leq 6/5$, we have 

    \[|1-(1+4e^r ab)| \leq 4 e^{\varepsilon} \varepsilon^2 e^{-4\rho} \leq \frac{24}{5} \varepsilon^2 \leq \frac{2}{15}.\] Therefore, we can estimate

    \[\left|\frac{e^r a}{1+4e^r a b}\right| \leq \frac{15}{13} e^r |a| \leq 3 |a|,\] and similarly for the $N_+$ coordinate of $(n_-(a)h(r)n_+(b))^{-1}$. Finally, to estimate the $H$ coordinate of the inverse, the mean value theorem implies that 

    \[|\log(1+4e^r ab)| \leq \frac{60}{13} e^r |ab|,\] so 

    \[|-r + 2\log(1+4e^rab)| \leq \varepsilon + 2\frac{60}{13}\cdot \frac{6}{5} \cdot \frac{1}{6} \varepsilon < 3\varepsilon,\] which proves the lemma.
    \end{enumerate}
\end{proof}

\printbibliography

\end{document}